\documentclass[11pt,a4paper]{article}
\usepackage[a4paper,margin=25mm,top=24mm,bottom=25mm]{geometry}
\usepackage[T1]{fontenc}
\PassOptionsToPackage{hypertexnames=false}{hyperref}
\usepackage{lmodern,microtype,mathtools,amssymb,amsthm,enumitem,xcolor,hyperref,fancyhdr}
\usepackage{graphicx,placeins}
\definecolor{ink}{HTML}{152839}
\definecolor{accent}{HTML}{18596A}
\hypersetup{colorlinks=true,linkcolor=accent,urlcolor=accent,pdftitle={Policy Iteration for Controlled Diffusion}}
\makeatletter\let\@afterindentfalse\@afterindenttrue\@afterindenttrue\makeatother
\setlist{nosep,leftmargin=*,topsep=4pt}
\allowdisplaybreaks[2]
\newtheorem{theorem}{Theorem}[section]

\DeclareMathOperator{\KL}{KL}
\DeclareMathOperator{\tr}{tr}

\newcommand{\R}{\mathbb R}
\newcommand{\E}{\mathbb E}
\newcommand{\cP}{\mathcal P}
\newcommand{\cL}{\mathcal L}
\newcommand{\eps}{\varepsilon}

\pdfmapfile{lm.map}
\pdfmapfile{+cm.map}
\pdfmapfile{+euler.map}
\pdfmapfile{+symbols.map}
\pdfmapfile{+latxfont.map}
\newcommand{\Pp}{\mathbb P}

\DeclareMathOperator{\TV}{TV}

\newcommand{\ind}{\mathbf 1}
\newtheorem{lemma}[theorem]{Lemma}
\newtheorem{proposition}[theorem]{Proposition}
\theoremstyle{definition}
\newtheorem{remark}{Remark}[section]
\newtheorem{entropyremark}[remark]{Remark}

\theoremstyle{definition}

\begin{document}
\title{Policy Iteration Convergence for Exploratory Stochastic Control with Controlled Diffusion}
\author{%
  Shuoqing Deng\thanks{Department of Mathematics, The Hong Kong University of Science and Technology. Email: \texttt{masdeng@ust.hk}.}\and
  Jixin Wang\thanks{Department of Mathematics, The Hong Kong University of Science and Technology. Email: \texttt{wangjx@ust.hk}.}\and
  Xiang Yu\thanks{Department of Applied Mathematics, The Hong Kong Polytechnic University. Email: \texttt{xiang.yu@polyu.edu.hk}.}\and
  Jiacheng Zhang\thanks{Department of Statistics and Data Science, The Chinese University of Hong Kong. Email: \texttt{jiachengzhang@cuhk.edu.hk}.}%
}
\date{\vspace{-0.4in}}
\maketitle

\begin{abstract}
We study the convergence of policy iteration algorithm (PIA) for stochastic control problems over finite horizon under Kullback--Leibler divergence regularization, where the control enters both the drift and the diffusion coefficient. We employ a Bellman residual argument together with local parabolic estimates and viscosity comparison to establish the local uniform convergence of the iterated value functions to the unique bounded continuous viscosity solution of the regularized HJB equation. This allows us to avoid the strong Hessian convergence across iterations. Moreover, we prove that the limiting value function is a local classical H\"older solution as well as the local $L^p$ convergence of the iterated policies towards the optimal policy.  The methodology and PIA convergence are also extended to stochastic control problems with absorption, illustrated by a numerical example in proportional reinsurance.
\end{abstract}

\vspace{4pt}
\section{Introduction}

We consider policy iteration for finite-horizon stochastic control problems on $Q_T=[0,T]\times\R^d$ where both the drift $b(t,x,a)$ and the uniformly elliptic diffusion covariance $2A^a(t,x)=\sigma(t,x,a)\sigma(t,x,a)^\top$ are controlled. In the weak formulation using relaxed controls~\cite{ekt}, the objective is regularized by a Kullback--Leibler (KL) entropy penalty $-\lambda\KL(\nu_s\|m)$, where $m$ is a reference law on some action space $\mathsf A$, for a fixed parameter $\lambda>0$. Set $z=(t,x)$, and let $\cL^\pi$ and $f^\pi$ be the averaged generator and running reward associated with a feedback law $\pi$. The policy iteration scheme begins with $\pi_0=m$ and alternates between linear parabolic policy evaluation and Gibbs policy improvement:
\begin{equation*}
\begin{gathered}
\partial_t u_n+\cL^{\pi_n}u_n+f^{\pi_n}-\lambda\KL(\pi_n\|m)=0 \quad (t<T),\qquad
u_n(T,\cdot)=g,\\
\pi_{n+1}(z)=G(z,D_xu_n(z),D_x^2u_n(z)),
\end{gathered}
\end{equation*}
where $G(z,D_xu_n,D_x^2u_n)$ is the unique probability law that maximizes $\nu\mapsto\cL^\nu u_n(z)+f^\nu(z)-\lambda\KL(\nu\|m)$.

The convergence of policy iteration algorithm (PIA) for classical continuous-time stochastic control was established by Jacka and Mijatovi\'c~\cite{jm} and by Kerimkulov, \v{S}i\v{s}ka, and Szpruch~\cite{kss}. To encourage the exploration by randomized polices, Wang, Zariphopoulou, and Zhou~\cite{wzz} proposed the entropy-regularized formulation in which the optimal policy is characterized as the Gibbs measure form. When model is known, Huang, Wang and Zhou~\cite{hwz} studied the convergence of PIA for stochastic control problems over an infinite horizon with drift control. Later, Tran, Wang and Zhang~\cite{trwz} obtained the convergence of PIA over an infinite horizon with a large discount rate, under a small perturbation condition on the covariance when the diffusion is controlled. Ma, Wang and Zhang ~\cite{mwz} developed a probabilistic approach to show the PIA convergence in both drift control problems and one-dimensional diffusion control problems under some additional model assumptions. For general time-inconsistent control problems with drift control under entropy regularization, \cite{hyz} proved the PIA convergence to the equilibrium policy. The PIA convergence was also established in \cite{wwy} for two-state mean-field control problems with Wright--Fisher common noise. Recently, for the finite-horizon multi-dimensional controlled-diffusion setting under entropy regularization, Miao~\cite{miao} proved the PIA convergence through Bellman residuals, proving global Sobolev convergence under structural assumptions on the covariance family, namely matrices proportional to a common smooth matrix field, or small anisotropic perturbations of scalar matrices. 

{In this paper, we revisit the PIA convergence for a general class of stochastic control problems when both drift and diffusion are under control. We establish the iteration convergence of both value functions and Gibbs-measure feedback policies in a multi-dimensional setting.  We then extend these results to optimal control problems with absorption, where the continuation value after absorption gives the rise of a boundary condition for the original problem.

Our contributions are twofold. First, we establish the PIA convergence without the structural restrictions on the covariance as posed in~\cite{trwz,miao}. Unlike in the drift-control setting of~\cite{hwz}, the Gibbs update depends on the Hessian now, which makes the uniform higher-order estimates across the iterations much more challenging to obtain. A key feature of our approach is that we first show that the monotone limit of the policy value functions is a viscosity supersolution of the exploratory HJB equation, without requiring strong convergence of their Hessians. We then identify this limit with the optimal value function by the viscosity comparison argument. We further lift its regularity to obtain a classical solution, and establish the convergence of the iterated Gibbs-measure feedback policies towards the optimal policy. 

Second, we develop a coupled policy iteration for the problem with absorption and prove the PIA convergence when different time-scales of boundary and interior updates arise during the iterations. In the special case when the boundary policy is only updated finitely many times, we can still show that the iteration converges to the optimal interior value associated with the continuation value. We illustrate the theoretical convergence results through a numerical example of proportional reinsurance as in~\cite{htreinsurance}.
}

The rest of the paper is organized as follows. Section~\ref{sec:results} presents two problem formulations and their corresponding policy iteration algorithms, and the main convergence results. Section~\ref{sec:reinsurance} presents an example in reinsurance and numerically illustrate the policy iteration convergence. Sections~\ref{sec:estimates} and~\ref{sec:abs-proofs} present the proofs of the main results.

\paragraph{Notations.}
For a metric space \(E\), use \(\cP(E)\) to denote its Borel probability measures.
We write \(|\cdot|\) for the Euclidean norm of a vector and the Frobenius norm of a matrix. Write \(\mathbb S^d\) for the real symmetric \(d\times d\) matrices.
Here $\|\mu-\nu\|_{\TV}=\sup_B|\mu(B)-\nu(B)|$, with the supremum
over Borel sets in \(E\).
For \(\nu,m\in\cP(E)\), write \(\KL(\nu\|m)=\int_E\log(d\nu/dm)\,d\nu\) if \(\nu\ll m\), and \(\KL(\nu\|m)=+\infty\) otherwise.
Fix \(T>0\) and \(d\ge1\), and write \(Q_T=[0,T]\times\R^d\). For a function \(v\) on \(Q_T\), denote \(D_xv\) and \(D_x^2v\) as gradient and Hessian with respect to \(x\). For \(z=(t,x)\) and \(z'=(t',x')\) in \(Q_T\), set
\[
 \rho(z,z')=|t-t'|^{1/2}+|x-x'|.
\]
We write \(C_b(E)\) for bounded continuous functions on \(E\) and \(\|\cdot\|_\infty\) for the supremum norm. For a function \(v\) on \(Q'\subseteq Q_T\), the parabolic H\"older seminorm is
\[
 [v]_{\alpha/2,\alpha;Q'}=\sup_{\substack{z,z'\in Q'\\z\ne z'}}
       \frac{|v(z)-v(z')|}{\rho(z,z')^\alpha}.
\]
We omit the domain in a subscript when it is clear and write
\(\|v\|_{\alpha/2,\alpha}=\|v\|_\infty+[v]_{\alpha/2,\alpha}\).
For \(v\in C^{1+\alpha/2,\,2+\alpha}\), the derivatives \(\partial_tv\) and \(D_x^2v\) are parabolically \(\alpha\)-H\"older continuous.

\newpage
\section[Problem Formulation and Main Results]{Problem Formulation and Main Results}\label{sec:results}

We first prove convergence of policy iteration for controlled diffusions, and then apply the result to a control problem with absorption.

\subsection{Policy iteration in controlled diffusion model}\label{sec:models}

\paragraph{Model and policy iteration.}
Let \(\mathsf A\) be the action space and \(m\in\cP(\mathsf A)\) the reference law. For an integer \(q\ge1\), the Borel coefficients and payoffs are
\begin{gather*}
 b:Q_T\times\mathsf A\to\R^d,\qquad
 \sigma:Q_T\times\mathsf A\to\R^{d\times q},\qquad
 A^a(t,x)=\tfrac12\sigma(t,x,a)\sigma(t,x,a)^\top,\\
 f:Q_T\times\mathsf A\to\R,\qquad g:\R^d\to\R.
\end{gather*}
For \(z=(t,x)\in Q_T\) and \(a\in\mathsf A\), the generator acting on a smooth function \(w\) is
\[
 \mathcal L^a w(z)=b(z,a)\cdot D_xw(z)+\tr\bigl(A^a(z)D_x^2w(z)\bigr).
\]

For $\nu\in\cP(\mathsf A)$, define the averaged coefficients and operator by
\[
 (b^\nu,A^\nu,f^\nu)(z)=\int_{\mathsf A}(b(z,a),A^a(z),f(z,a))\,\nu(da),
 \qquad \mathcal L^\nu w(z)=\int_{\mathsf A}\mathcal L^a w(z)\,\nu(da).
\]
We consider a weak formulation, where the filtered probability space and the \(d\)-dimensional Brownian motion \(W\) are part of the choice of control. A relaxed control is a progressively measurable \(\cP(\mathsf A)\)-valued process \(\nu=(\nu_s)_{t\le s\le T}\), with a state \(X\) satisfying
\[
 X_s=x+\int_t^s b^{\nu_r}(r,X_r)\,dr
           +\int_t^s\big(2A^{\nu_r}(r,X_r)\big)^{1/2}\,dW_r,\qquad t\le s\le T.
\]
For \(\lambda>0\), define the expected payoff by
\[
 J(t,x;\nu)=
 \E_{t,x}^{\nu}\!\left[g(X_T)+\int_t^T
             (f^{\nu_s}(s,X_s)-\lambda\KL(\nu_s\|m))\,ds\right],
\]
where \(\E_{t,x}^{\nu}\) is taken under the controlled law starting from \((t,x)\), and the reference law \(m\) is as in (H3).
Let \(\mathcal U(t,x)\) consist of the relaxed controls from \((t,x)\) with finite expected payoff. The value function is
\[
 U(t,x)=\sup_{\nu\in\mathcal U(t,x)}J(t,x;\nu).
\]
Set $k(\nu)=\lambda\KL(\nu\|m)$ and write $k(\pi)(z)=k(\pi(z))$
for a feedback $\pi$. For \(z\in Q_T\), \(p\in\R^d\) and \(M\in\mathbb S^d\), define
\[
 H(z,p,M)=\sup_{\nu\in\cP(\mathsf A)}
   \bigl\{b^\nu(z)\cdot p+\tr(A^\nu(z)M)+f^\nu(z)-k(\nu)\bigr\}.
\]

The associated HJB equation is
\begin{equation}
 -\partial_t U-H(z,D_xU,D_x^2U)=0,\qquad U(T,\cdot)=g.
 \label{eq:HJB}
\end{equation}

For each \((z,p,M)\), the supremum defining \(H(z,p,M)\) is attained at the Gibbs form
\begin{equation}
 G(z,p,M)(da)=
 \frac{\exp\bigl(\lambda^{-1}[b(z,a)\cdot p+\tr(A^a(z)M)+f(z,a)]\bigr)}
      {\displaystyle\int_{\mathsf A}
        \exp\bigl(\lambda^{-1}[b(z,a')\cdot p+\tr(A^{a'}(z)M)+f(z,a')]\bigr)\,m(da')}
 \,m(da).
 \label{eq:G}
\end{equation}

Set \(\pi_0(z)=m\). For each \(n\ge0\), solve \eqref{eq:eval} for \(u_n\) given \(\pi_n\), then update the policy by \eqref{eq:improve}:
\begin{gather}
 \left\{
 \begin{aligned}
  \partial_tu_n+\mathcal L^{\pi_n}u_n+f^{\pi_n}
                      -k(\pi_n)&=0 &&\text{for }t<T,\\
  u_n(T,\cdot)&=g,
 \end{aligned}
 \right.
 \label{eq:eval}\\
 \pi_{n+1}(z)=G(z,D_xu_n(z),D_x^2u_n(z)),\qquad t<T.
 \label{eq:improve}
\end{gather}

\paragraph{Assumptions.}
The coefficient regularity in (H1) and uniform ellipticity in (H2) give classical solvability of the linear policy evaluation equations; (H3) is used to control the entropy penalty along the iteration.

\textbf{(H1)} For some $0<\alpha<1$ and $K<\infty$,
\begin{gather*}
 \sup_{a\in\mathsf A}\bigl(
 \|b(\cdot,a)\|_{\alpha/2,\alpha}+\|\sigma(\cdot,a)\|_{\alpha/2,\alpha}
 +\|f(\cdot,a)\|_{\alpha/2,\alpha}\bigr)\le K,\\
 \sup_{(t,a)\in[0,T]\times\mathsf A} \left(|b(t,x,a)-b(t,y,a)|
                     +|\sigma(t,x,a)-\sigma(t,y,a)|\right) \le K|x-y|,\qquad \forall\,x,y\in\R^d,\\
 g\in C_b(\R^d).
\end{gather*}

\textbf{(H2)} There are $0<\kappa\le K_A<\infty$ such that
\[
 \kappa|\xi|^2\le \xi^\top A^a(z)\xi\le K_A|\xi|^2
       \qquad(z\in Q_T,\ a\in\mathsf A,\ \xi\in\R^d).
\]

\textbf{(H3)} Assume either
\begin{enumerate}[label=(\alph*)]
\item $\mathsf A=\{a_1,\ldots,a_N\}$ and $\min_i m(\{a_i\})>0$; or
\item $(\mathsf A,d_{\mathsf A})$ is nonempty and compact, and for some $L,c,k,r_0>0,\ \beta\in(0,1]$,
\begin{gather*}
 \sup_{z\in Q_T}\big(|b(z,a)-b(z,a')|+|A^a(z)-A^{a'}(z)|\big)
      \le Ld_{\mathsf A}(a,a')^{\beta},\qquad \forall\,a,a'\in\mathsf A,\\
 \inf_{a\in\mathsf A} m\big(B_{\mathsf A}(a,r)\big) \ge c r^k
                     \qquad \forall\,r\in(0,r_0].
\end{gather*}
Here $B_{\mathsf A}(a,r)=\{a'\in\mathsf A:d_{\mathsf A}(a,a')<r\}$.
\end{enumerate}
\begin{entropyremark}
One can recover Shannon entropy, up to an additive constant, by choosing \(m\) to be the uniform probability measure on \(\mathsf A\) which has positive Lebesgue measure. For this choice of \(m\), the local volume bound in~\cite[Assumption~3.1(v)]{wwy} yields the lower bound assumption in (H3)(b) with exponent \(\ell\), as does the uniform cone condition in~\cite{hwz}. We do not impose smoothness or convexity assumptions on \(\mathsf A\) and (H3)(b) allows nonuniform reference measures and other exponents.
\end{entropyremark}

The first theorem establishes convergence of the value and policy iterates and identifies the limiting value as the classical HJB solution.

\begin{theorem}%[Policy iteration at a fixed temperature]
\label{thm:main}
Assume {\rm(H1)--(H3)} and fix $\lambda>0$.
\begin{enumerate}[label=\textup{(\roman*)},leftmargin=*]
\item For each $n\ge0$, the policy evaluation equation \eqref{eq:eval}
has a unique bounded classical solution, with
\[
 u_n=J(\,\cdot\,;\pi_n),\qquad
 u_n\in C_{\rm loc}^{1+\alpha/2,\,2+\alpha}([0,T)\times\R^d),
\]
where $\alpha$ is the exponent in {\rm(H1)}.
\item For every $n\ge0$, $u_n\le u_{n+1}\le U$. As $n\to\infty$,
\[
 u_n\longrightarrow U
\]
locally uniformly on $[0,T]\times\R^d$.
\item $U$ is the unique bounded classical solution of \eqref{eq:HJB}, and
\[
 U\in C_{\rm loc}^{1+\alpha/2,\,2+\alpha}([0,T)\times\R^d).
\]
\item The Gibbs feedback
\[
 \pi^*(t,x)=G(t,x,D_xU(t,x),D_x^2U(t,x))
\]
attains $U$ in the weak formulation.
\item For every $1\le p<\infty$ and every compact
$K\subset(0,T)\times\R^d$,
\[
 \big\|\,\|\pi_n-\pi^*\|_{\TV}\,\big\|_{L^p(K)}\longrightarrow0
 \qquad(n\to\infty).
\]
\end{enumerate}
\end{theorem}

The proof is given in Sections~\ref{sec:proof-basic}--\ref{sec:basic-feedback}.

\subsection{Policy iteration with state absorption}\label{sec:abs-model}

We next extend the policy iteration result in Section~\ref{sec:models} to stochastic control problems with state absorption. The space state in this section is \(Z=(X,R)\), where \(X\) takes values in \(\R^d\) and \(R\) in \([0,\infty)\). When \(R\) reaches zero, it stays at zero, while \(X\) remains controlled until \(T\). 

We use the subscripts \(+\) and \(\partial\) to refer to the interior and boundary stages, respectively. For \(j\in\{+,\partial\}\),
let $\mathsf A_j,m_j,b_j,\sigma_j,f_j$ be the action set, reference law, drift, diffusion factor, and reward, and set
$A_j^a=\tfrac12\sigma_j^a(\sigma_j^a)^\top$.
The interior coefficients are functions of \((t,x,r,a)\) for \(r>0\), and the boundary coefficients are functions of \((t,x,a)\), with \(a\in\mathsf A_j\) in each stage. The relaxed dynamics are as in Section~\ref{sec:models}, using \(b_j^\nu\) and \((2A_j^\nu)^{1/2}\) in the corresponding state dimension.

Denote \(D\) as the interior state space and \(\Gamma\) as the absorbing boundary:
\[
 D=\R^d\times(0,\infty),\qquad \Gamma=\R^d\times\{0\}.
\]
From an interior initial state \(Z_t=z=(x,r)\in D\), define the first hitting time and its truncation at \(T\) by
\[
 \tau=\inf\{s\ge t:R_s=0\},\qquad
 \theta=\tau\wedge T,\qquad \inf\varnothing=+\infty.
\]
\paragraph{Value functions and HJB equations.}

Set $\lambda_+,\lambda_\partial>0$ independently and write
$k_j(\nu)=\lambda_j\KL(\nu\|m_j)$ for $j\in\{\partial,+\}$.
Given the terminal payoff \(g_\partial:\R^d\to\R\), the expected payoff for the boundary dynamics starting from \(X_t=x\) is
\begin{equation*}
 J_\partial(t,x;\nu)=\E_{t,x}^{\nu}\!\left[
   g_\partial(X_T)+\int_t^T
   \big(f_\partial^{\nu_s}(s,X_s)-k_\partial(\nu_s)\big)\,ds\right].
\end{equation*}
Let \(\mathcal U_\partial(t,x)\) consist of the relaxed controls for these dynamics with finite expected payoff. The boundary value is
\[
 \Phi^*(t,x)=\sup_{\nu^\partial\in\mathcal U_\partial(t,x)}J_\partial(t,x;\nu^\partial).
\]
The continuation value used at the boundary can change during policy iteration. For a bounded continuation value \(\Psi\) with \(\Psi(T,x)=g_\partial(x)\) and a terminal payoff \(g_+:\overline D\to\R\), define the payoff upon stopping and the expected payoff by
\begin{align}
 G_\Psi(\theta,Z_\theta)&=
 \begin{cases}
   \Psi(\tau,X_\tau),&\tau<T,\\
   g_+(Z_T),&\tau\ge T,
 \end{cases}
 \notag\\
 J_+^\Psi(t,z;\nu)
    &=\E_{t,z}^{\nu}\!\left[
        \int_t^\theta\big(f_+^{\nu_s}(s,Z_s)-k_+(\nu_s)\big)\,ds
        +G_\Psi(\theta,Z_\theta)\right].
 \label{eq:killed}
\end{align}
For \(z\in D\), let \(\mathcal U_+(t,z)\) consist of the relaxed controls for the interior dynamics starting from \(Z_t=z\), stopped at \(\theta\), with finite expected payoff. Taking \(\Psi=\Phi^*\) gives the value of the absorption problem:
\[
 U^{\rm abs}(t,z)=\sup_{\nu^+\in\mathcal U_+(t,z)}J_+^{\Phi^*}(t,z;\nu^+).
\]
For a starting point on $\Gamma$, set $U^{\rm abs}(t,x,0)=\Phi^*(t,x)$.

As in Section~\ref{sec:models}, we work in a weak formulation. A pair of controls \((\nu^+,\nu^\partial)\) is admissible if both are progressively measurable on the same probability space, where the interior dynamics are controlled by \(\nu^+\) and the boundary dynamics start from \((\tau, X_\tau)\) controlled by \(\nu^\partial\), with finite expected payoff for the joined process.

For \(j\in\{+,\partial\}\), define \(H_j\) and \(G_j\) by the variational definition of \(H\) in Section~\ref{sec:models} and the Gibbs formula~\eqref{eq:G}, in each stage \(j\). The associated HJB system is
\begin{align}
 -\partial_t\Phi-H_\partial(t,x,D_x\Phi,D_x^2\Phi)
 &=0 &&\text{in }(0,T)\times\R^d,\notag\\
 -\partial_tu-H_+(t,z,D_zu,D_z^2u)
 &=0 &&\text{in }(0,T)\times D,\notag\\
 \Phi(T,x)&=g_\partial(x) &&\text{for }x\in\R^d,\notag\\
 u(T,z)&=g_+(z) &&\text{for }z\in\overline D,\notag\\
 u(t,x,0)&=\Phi(t,x) &&\text{for }(t,x)\in[0,T)\times\R^d.
 \label{eq:abs-hjb}
\end{align}

\paragraph{Boundary and interior updates.}

Set $\pi_0^+=m_+$ and $\pi_0^\partial=m_\partial$. Let $(\ell_n)_{n\ge0}$ be a nondecreasing sequence of nonnegative integers
with $\ell_0=0$. 
The values and updates are
\begin{gather}
 \Phi_{\ell_n}=J_\partial(\,\cdot\,;\pi_{\ell_n}^\partial),
 \qquad U_n=J_+^{\Phi_{\ell_n}}(\,\cdot\,;\pi_n^+),\label{eq:abs-evaluation-rule}\\
 \pi_{\ell_n+1}^{\partial}(t,x)
    =G_\partial(t,x,D_x\Phi_{\ell_n}(t,x),D_x^2\Phi_{\ell_n}(t,x)),
    \qquad (t,x)\in[0,T)\times\R^d,\\
 \pi_{n+1}^{+}(t,z)
    =G_+(t,z,D_zU_n(t,z),D_z^2U_n(t,z)),
    \qquad (t,z)\in[0,T)\times D.
 \label{eq:synch}
\end{gather}
The evaluation equations are
\begin{equation}
 \left\{
 \begin{aligned}
  &\partial_t\Phi_{\ell_n}+\mathcal L_\partial^{\pi_{\ell_n}^\partial}\Phi_{\ell_n}
       +f_\partial^{\pi_{\ell_n}^\partial}-k_\partial(\pi_{\ell_n}^\partial)=0,\\
  &\Phi_{\ell_n}(T,x)=g_\partial(x),
 \end{aligned}
 \right.
 \quad
 \left\{
 \begin{aligned}
  &\partial_tU_n+\mathcal L_+^{\pi_n^+}U_n
       +f_+^{\pi_n^+}-k_+(\pi_n^+)=0,\\
  &U_n(T,z)=g_+(z),\\
  &U_n(t,x,0)=\Phi_{\ell_n}(t,x).
 \end{aligned}
 \right.
 \label{eq:side}
\end{equation}

Assumption (A) is used for the classical solvaibility of the linear PDE in each stage and matches the two terminal payoffs at the boundary.

\paragraph{Assumption (A).}
For each \(j\in\{+,\partial\}\), assume (H1)--(H3) for \((b_j,\sigma_j,f_j,g_j,\mathsf A_j,m_j)\), with \(g_+\in C_b(\overline D)\) and \(g_+(x,0)=g_\partial(x)\) for all \(x\in\R^d\). Choose a common H\"older exponent $\alpha$ in (H1)
for both stages, taking the smaller exponent if they differ.
The ellipticity bounds in (H2) are
\begin{equation}
 \begin{gathered}
 \kappa_+ I_{d+1}\le A_+^a(t,x,r)\le K_{A,+}I_{d+1},
 \qquad a\in\mathsf A_+,\\
 \kappa_\partial I_d\le A_\partial^a(t,x)\le K_{A,\partial}I_d,
 \qquad a\in\mathsf A_\partial.
 \end{gathered}
 \label{eq:stages}
\end{equation}
The next theorem establishes convergence of policy iteration for the absorption problem. It also covers the case of finitely many boundary updates.

\begin{theorem}%[Policy iteration with absorption and asynchronous updates]
\label{thm:abs}
Let Assumption (A) hold and fix $\lambda_+,\lambda_\partial>0$.
Consider the iteration \eqref{eq:abs-evaluation-rule}--\eqref{eq:side}.
\begin{enumerate}[label=(\roman*)]
\item For every $n\ge0$, \eqref{eq:side} admits a unique bounded classical
solution pair $(\Phi_{\ell_n},U_n)$, and
\[
 \Phi_{\ell_n}\in C_{\rm loc}^{1+\alpha/2,\,2+\alpha}([0,T)\times\R^d),
 \qquad U_n\in C_{\rm loc}^{1+\alpha/2,\,2+\alpha}([0,T)\times D).
\]

\item For every $n\ge0$,
\[
 \Phi_{\ell_n}\le\Phi_{\ell_{n+1}}\le\Phi^*,\qquad
 U_n\le U_{n+1}\le U^{\rm abs}.
\]
As $n\to\infty$,
\[
 (\Phi_{\ell_n},U_n)\longrightarrow
 \begin{cases}
  (\Phi^*,U^{\rm abs}), & \ell_n\to\infty,\\
  \bigl(\Phi_L,\sup_{\nu^+}J_+^{\Phi_L}(\,\cdot\,;\nu^+)\bigr),
      & \ell_n\to L<\infty,
 \end{cases}
\]
locally uniformly on $[0,T]\times\R^d$ and $[0,T]\times\overline D$,
respectively.

\item $(\Phi^*,U^{\rm abs})$ is the unique bounded classical solution of
\eqref{eq:abs-hjb}, and
\[
 \Phi^*\in C_{\rm loc}^{1+\alpha/2,\,2+\alpha}([0,T)\times\R^d),
 \qquad U^{\rm abs}\in C_{\rm loc}^{1+\alpha/2,\,2+\alpha}([0,T)\times D).
\]

\item Define the feedbacks
\begin{gather*}
 \pi^{\partial,*}(t,x)=G_\partial(t,x,D_x\Phi^*(t,x),D_x^2\Phi^*(t,x)),\\
 \pi^{+,*}(t,z)=G_+(t,z,D_zU^{\rm abs}(t,z),D_z^2U^{\rm abs}(t,z)).
\end{gather*}
Then
\[
 J_\partial(t,x;\pi^{\partial,*})=\Phi^*(t,x),\qquad
 J_+^{\Phi^*}(t,z;\pi^{+,*})=U^{\rm abs}(t,z).
\]
The control given by
\[
 \begin{cases}
  \pi^{+,*}(s,Z_s), & t\le s<\theta,\\
  \pi^{\partial,*}(s,X_s), & \tau\le s<T,\quad \tau<T,
 \end{cases}
\]
is admissible and attains $U^{\rm abs}$ among all admissible pairs
of controls.
\item If $\ell_n\to\infty$, then for every $1\le p<\infty$, as $n\to\infty$,
\begin{align*}
 \big\|\,\|\pi_{\ell_n}^\partial-\pi^{\partial,*}\|_{\TV}\,\big\|_{L^p(K)}
 &\longrightarrow0,\qquad K\subset(0,T)\times\R^d\ \text{compact},\\
 \big\|\,\|\pi_n^+-\pi^{+,*}\|_{\TV}\,\big\|_{L^p(K)}
 &\longrightarrow0,\qquad K\subset(0,T)\times D\ \text{compact}.
\end{align*}
\end{enumerate}
\end{theorem}

The proof is given in Sections~\ref{sec:proof-abs}--\ref{sec:abs-feedback}.

\section{Numerical Example: Proportional Reinsurance}\label{sec:reinsurance}

\paragraph{Model.}
Consider an insurer with an underwriting book whose capital is kept
separate from its other business. Denote $R$ as the reserve of this book
and $X$ as the surplus of the remaining business. In this model, the insurer does not
recapitalize the book, which means when $R$ first reaches zero, the reserve of this book stays at zero, while the insurer continues to manage
$X$ until $T$.

Define retentions as $u$ and $v$, which is the proportions of each claim that the insurer bears on the
remaining business and on the book, respectively. Let us consider a diffusion model \cite{htreinsurance}, where the drift is affine in the retentions, and 
the volatility is proportional to it.
Assume that the claim shocks are independent. Then the
dynamics for $X$ and $R$, with constant $b_X,b_R\in\R$, $\ell_X,\ell_R>0$ and an action $(u,v)$ are
\begin{align*}
 dX_s&=(b_X+\ell_X u)\,ds+3u\,dW_s^X,\\
 dR_s&=(b_R+\ell_R v)\,ds+3v\,dW_s^R.
\end{align*}
When $R=0$, $X$ continues according to the first equation.
Let $I=[1/3,1]$ and let $m_I$ be uniform measure on $I$. The action sets and reference laws we considered here are
\[
 (\mathsf A_+,m_+)=(I^2,m_I\otimes m_I),\qquad
 (\mathsf A_\partial,m_\partial)=(I,m_I).
\]
For a fixed action, the second-order coefficients are
\[
 A_+^{(u,v)}=\tfrac92\operatorname{diag}(u^2,v^2),
 \qquad A_\partial^u=\tfrac92 u^2 .
\]
Under a relaxed control, we average the drift and the second-order coefficients
under the action law. We set $f_+=f_\partial=0$.
The two terminal payoffs are
\begin{gather*}
 g_\partial(x)=\tanh(x/L),\\
 g_+(x,r)=g_\partial(x)+\gamma(1-e^{-r/L})
             \bigl(1+\tfrac12g_\partial(x)\bigr),
 \qquad L,\gamma>0.
\end{gather*}
Let $\tau$ be the first time $R$ reaches zero and set
$\theta=\tau\wedge T, 
$ and $\lambda_+,\lambda_\partial>0$. The payoff for an admissible pair
$\nu := (\nu^+,\nu^\partial)$ from Section~\ref{sec:abs-model} is
\[
 \begin{aligned}
 J(t,x,r;\nu)
 =\E^{\nu}_{t,x,r}\Bigg[
      -\int_t^\theta k_+(\nu_s^+)\,ds
      +\ind_{\{\tau\ge T\}}g_+(X_T,R_T)
 +\ind_{\{\tau<T\}}\bigg(
      g_\partial(X_T)-\int_\theta^T k_\partial(\nu_s^\partial)\,ds
      \bigg)\Bigg].
 \end{aligned}
\]
The insurer maximizes this payoff over the admissible pairs:
\[
 U^{\rm abs}(t,x,r)
   =\sup_{\nu}
        J(t,x,r;\nu),\qquad r>0.
\]
Both terminal payoffs are bounded and $g_+(x,0)=g_\partial(x)$.
The coefficients are independent of time and state and Lipschitz in the actions.
The reference laws satisfy (H3)(b), and the eigenvalues of the second-order
coefficients lie in $[1/2,9/2]$ which implies the ellipticity. Thus we can apply Theorem~\ref{thm:abs}.

\paragraph{The covariance family.}
The covariances before closure are
\[
 2A_+^{(u,v)}=\operatorname{diag}(9u^2,9v^2),
 \qquad (u,v)\in I^2.
\]

Notice that the
covariances are not proportional to some single matrix. Moreover,
the second matrix class of \cite[Assumption~2.1]{miao} would require
\[
 2A_+^{(u,v)}=s_{u,v} I_2+E_{u,v},\qquad
 \|E_{u,v}\|_{\rm F}\le e_0<s_{u,v}
 \quad\text{for all }(u,v)\in I^2,
\]
where $I_2$ is the identity matrix and $e_0$ is a common bound.
For $(u,v)=(1/3,1/3)$ the covariance is $I_2$. With
$s_0=s_{1/3,1/3}$, we have
\[
 \sqrt{2}\,|1-s_0|\le e_0,\qquad
 e_0<s_0\le 1+e_0/\sqrt{2},
\]
so $e_0<2+\sqrt{2}$. For $(u,v)=(1,1/3)$ the covariance is
$\operatorname{diag}(9,1)$. For any $s\in\R$,
\[
 \|\operatorname{diag}(9,1)-s I_2\|_{\rm F}^2
 = (9-s)^2+(1-s)^2=2(s-5)^2+32.
\]
Hence $e_0\ge 4\sqrt{2}$, contradicting $ e_0<2+\sqrt{2} $. 
This shows that the covariance family does not satisfy \cite[Assumption~2.1]{miao}.

Let $\Phi_0$ and $\Phi_1$ be the values of the reference boundary policy
and its first Gibbs update. We then make two comparisons. First, we evaluate the interior reference
policy $m_+$ with each continuation value $\Phi_0$ and $\Phi_1$, and show
that the resulting first Gibbs updates assign different distributions
to $v$ at some interior state. Second, we optimize the interior policy separately
with $\Phi_0$ and $\Phi^*$. It can be concluded that if the insurer plans to use the optimal
policy for the remaining business rather than the fixed reference
policy after the book is closed, they can pass a smaller share of the separate book's claims
to the reinsurer on average. This strict comparison holds on a nonempty open set of states before closure.

\paragraph{Effect of updating the continuation value.}
If $\Phi_1=\Phi_0$, comparing the evaluation equations for
$\Phi_0$ under $m_I$ and $\Phi_1$ under $\pi_1^\partial$ gives
$\lambda_\partial\KL(m_I\Vert\pi_1^\partial)=0$ by \eqref{eq:identity}.
Therefore $\pi_1^\partial=m_I$, which means the term 
$(b_X+\ell_X u)\partial_x\Phi_0+\frac92u^2\partial_{xx}\Phi_0$ in the Gibbs policy 
would be constant in $u$. The linear term in $u$ forces
$\partial_x\Phi_0=0$, contrary to the nonconstant terminal payoff.
We can conclude that $\Phi_1\neq\Phi_0$.

Fix the interior reference policy $m_+$. We use the stopped payoff
$J_+^\Psi$ from Section~\ref{sec:abs-model}, and set
\[
 w_i(t,x,r):=J_+^{\Phi_i}(t,x,r;m_+)\quad (i=0,1),\qquad
 \Delta U:=w_1-w_0 .
\]
Let $\pi_{1,i}^+$ be the Gibbs update from $w_i$. Both $w_i$ are locally classical by Lemma~\ref{lem:stopped-eval}, and we have
\[
 \Delta U(t,x,r)=\E^{m_+}_{t,x,r}
  \left[\ind_{\{\tau<T\}}(\Phi_1-\Phi_0)(\tau,X_\tau)\right],
 \qquad
 \Delta U(t,x,0)=(\Phi_1-\Phi_0)(t,x).
\]
For any interior policy $\nu^+$, set $\bar b_s=\int_{I^2}(b_R+\ell_Rv)\,\nu_s^+(du,dv)$
and $M_s=R_{s\wedge\theta}-r-\int_t^{s\wedge\theta}\bar b_a\,da$.
Set $B=\sup_{v\in I}|b_R+\ell_Rv|$.
On $\{\tau<T\}$, we obtain
\[
 0=R_\tau=r+\int_t^\tau\bar b_s\,ds+M_\tau,\qquad
 -M_T=-M_\tau\ge r-BT.
\]
Since $\langle M\rangle_T\le9T$, the exponential martingale inequality gives
\begin{equation}
 \Pp_{t,x,r}^{\nu^+}(\tau<T)
 \le \Pp_{t,x,r}^{\nu^+}(-M_T\ge r-BT)
 \le e^{-(r-BT)^2/(18T)},\qquad r>BT.
 \label{eq:example-hit-bound}
\end{equation}
Applying \eqref{eq:example-hit-bound} under $m_+$ yields
$\Delta U(t,x,r)\to0$ as $r\to\infty$.

For each $w_i$, the Gibbs policy separates into a term in $u$ and a
term in $v$. Then the marginal density of $v$ under $\pi_{1,i}^+$ with respect to $m_I$ is
\[
 p_i(v)=
 \frac{\exp\!\bigl(\lambda_+^{-1}[\ell_R v\,\partial_r w_i+\tfrac92v^2\partial_{rr}w_i]\bigr)}
 {\displaystyle\int_I
      \exp\!\bigl(\lambda_+^{-1}[\ell_R a\,\partial_r w_i+\tfrac92a^2\partial_{rr}w_i]\bigr)
     m_I(da)} .
\]
At a fixed state, the normalizing integrals in the denominator  is independent of $v$, so
\[
 \lambda_+\partial_v\log\frac{p_1(v)}{p_0(v)}
 =\ell_R\partial_r\Delta U+9v\partial_{rr}\Delta U,\qquad v\in I.
\]
If $p_1=p_0$ at every state, this expression would vanish for all $v$,
forcing $\partial_r\Delta U=0$ everywhere. However, for a fixed $(t,x)$ with
$\Phi_1(t,x)>\Phi_0(t,x)$, Lemma~\ref{lem:payoff-data} gives the limit at zero:
\[
 \lim_{r\downarrow0}\Delta U(t,x,r)=\Delta U(t,x,0)>0,
 \qquad \lim_{r\to\infty}\Delta U(t,x,r)=0.
\]
This contradicts the assumption that $p_1=p_0$ everywhere. Thus the $v$-distributions of $\pi_{1,1}^+$ and $\pi_{1,0}^+$ differ at
some interior state.

\paragraph{Effect on the optimal retention.}
We compare the optimal interior $v$-distributions
under two continuation values: $\Phi^*$ from the optimal boundary feedback
and $\Phi_0$ from the reference policy $m_I$.
We optimize the interior policy separately with each continuation value:
\[
 U^{\rm abs}=\sup_{\nu^+}J_+^{\Phi^*}(\cdot;\nu^+),
 \qquad \widehat U:=\sup_{\nu^+}J_+^{\Phi_0}(\cdot;\nu^+).
\]
Let $p^*$ and $\widehat p$ denote the marginal density of $v$ under with respect
to $m_I$ under the optimal interior feedbacks obtained from $U^{\rm abs}$
and $\widehat U$, respectively.

Put $W:=U^{\rm abs}-\widehat U$. For any admissible interior policy $\nu^+$,
\[
 J_+^{\Phi^*}(t,x,r;\nu^+)-J_+^{\Phi_0}(t,x,r;\nu^+)
 =\E_{t,x,r}^{\nu^+}\!\left[\ind_{\{\tau<T\}}(\Phi^*-\Phi_0)(\tau,X_\tau)\right].
\]
By \eqref{eq:example-hit-bound}, taking suprema in the payoff comparison yields
\[
 0\le W(t,x,r)\le \|\Phi^*-\Phi_0\|_\infty
                     e^{-(r-BT)^2/(18T)},\qquad r>BT.
\]

Fix $(t,x)$ with $0<t<T$ where $\Phi_1(t,x)>\Phi_0(t,x)$. We have
$
 \Phi^*(t,x)\ge\Phi_1(t,x)>\Phi_0(t,x)$ and 
$W(t,x,0)=(\Phi^*-\Phi_0)(t,x)>0.
$
Write $F(r)=W(t,x,r)$ and choose $0<a<F(0)$ and $\eta>\ell_R/3$.
The bound on $W$ implies $F(r)=o(e^{-\eta r})$ as $r\to\infty$.
It follows that $F(r)-ae^{-\eta r}$ is positive at zero, negative for large
$r$, and converges to zero. By continuity of $F$, its negative minimum is attained at some $r_*>0$, where
\[
 F'(r_*)=-\eta a e^{-\eta r_*}<0,\qquad
 F''(r_*)\ge \eta^2 a e^{-\eta r_*}
      =-\eta F'(r_*)>-(\ell_R/3)F'(r_*).
\]
Then at $(t,x,r_*)$, we differentiate the log density ratio with respect
to $v$ and use the preceding bounds on $F'$ and $F''$ yields
\[
 \lambda_+\partial_v\log\frac{p^*(v)}{\widehat p(v)}
 =\ell_R\partial_rW+9v\partial_{rr}W
 \ge\ell_R\partial_rW+3\partial_{rr}W>0,\qquad v\in I.
\]
This implies that the continuous ratio $p^*/\widehat p$ is strictly increasing, and its
mean under $\widehat p\,dm_I$ is $1$. Thus, it crosses $1$ at a
unique $v_0\in(1/3,1)$ from below. We can conclude that the mean retention under $p^*$
is strictly higher than under $\widehat p$:
\[
 \int_I v(p^*-\widehat p)\,dm_I
 =\int_I (v-v_0)(p^*-\widehat p)\,dm_I>0 .
\]
By continuity of $\partial_rW$ and $\partial_{rr}W$, the strict
inequalities hold in an open neighborhood of $(t,x,r_*)$,
where the same mean comparison holds.

\paragraph{Numerical illustration.}
Set $(T,L,\gamma)=(1,2,0.4)$.
We take the drift parameters to be $(b_X,\ell_X)=(-0.4,1.2)$ and
$(b_R,\ell_R)=(-0.6,1.5)$.
Set $\lambda_+=\lambda_\partial=0.10$ and start from the reference
policies, with one boundary update and one interior update per round.
We use finite differences on the truncated domain $[-10,10]\times[0,9]$.
% Implementation: backward Euler, monotone finite differences,
% (Delta t, Delta x, Delta r) = (1/56, 1/4, 3/16); 18-point Gauss--Legendre
% quadrature in each action coordinate; omit outward jumps at artificial edges.

\begin{figure}[!htbp]
 \centering
 \includegraphics[width=\linewidth]{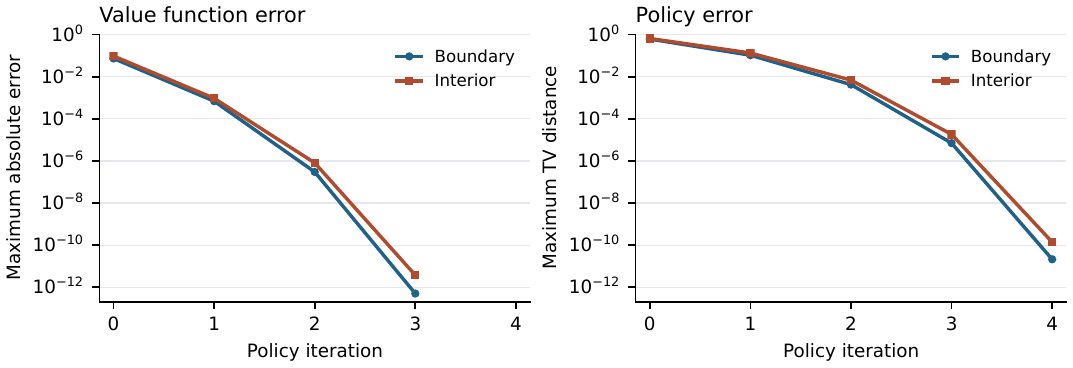}
 \caption{Convergence of the boundary and interior iterations.
 Left: maximum absolute value error. Right: maximum TV distance between
 the iterated and optimal policies on the grid.}
 \label{fig:reinsurance-convergence}
\end{figure}

For comparison, we solve the discrete HJB equations on the same grid
by Newton's method, first on the boundary and then in the interior.
Write $\Phi_h^*,U_h^*$ for these discrete solutions and
$\pi_h^{\partial,*},\pi_h^{+,*}$ for their Gibbs policies, where $h$ denotes
the grid. Figure~\ref{fig:reinsurance-convergence} plots the errors
\[
\begin{aligned}
\text{Boundary:}\quad &
 \max_{t,x}|\Phi_{\ell_n}(t,x)-\Phi_h^*(t,x)|,\qquad &
 &\max_{t,x}\|\pi_{\ell_n}^{\partial}(t,x)-\pi_h^{\partial,*}(t,x)\|_{\TV},\\
\text{Interior:}\quad &
 \max_{t,x,r}|U_n(t,x,r)-U_h^*(t,x,r)|,\qquad &
 &\max_{t,x,r}\|\pi_n^+(t,x,r)-\pi_h^{+,*}(t,x,r)\|_{\TV}.
\end{aligned}
\]
The maxima are over grid points in $[0,0.8]\times[-4,4]$ on the boundary
and in $[0,0.8]\times[-4,4]\times[0.6,4.5]$ in the interior.

\begin{figure}[!htbp]
 \centering
 % Crop the two original panel titles and label the vertical axes here.
 \resizebox{\linewidth}{!}{%
   \raisebox{\dimexpr 12bp-.5\height\relax}{\rotatebox{90}{\small\sffamily Mean retention}}%
   \kern2bp
   \raisebox{-.5\height}{%
     \includegraphics[trim=0bp 0bp 253.4bp 20bp,clip]{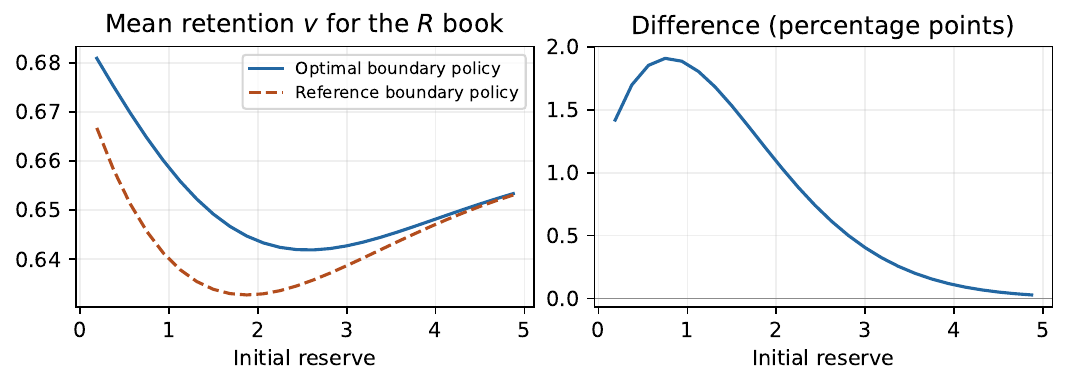}}%
   \kern5bp
   \raisebox{\dimexpr 12bp-.5\height\relax}{\rotatebox{90}{\small\sffamily Mean retention gap}}%
   \kern2bp
   \raisebox{-.5\height}{%
     \smash{\includegraphics[trim=259bp 0bp 230.4bp 14bp,clip]{reinsurance_retention.pdf}}%
     \includegraphics[trim=282bp 0bp 0bp 20bp,clip]{reinsurance_retention.pdf}}%
 }
 \caption{Mean retention $v$ for the $R$ book before closure, at $t=1/4$
 and $x=0$. The right panel shows the change in mean retention, in
 percentage points, from using the reference policy to using the optimal
 policy for $X$ after the $R$ book closes.}
 \label{fig:reinsurance-retention}
\end{figure}

For Figure~\ref{fig:reinsurance-retention}, we solve the interior problem
with boundary values $\Phi^*$ and $\Phi_0$. At $r=0.75$, mean retention
under $\Phi^*$ exceeds that under $\Phi_0$ by about 1.9 percentage points.
As the initial reserve increases, the gap first widens and then narrows. 
\FloatBarrier
\newpage
\section{Proofs of Policy Iteration Convergence}\label{sec:estimates}

Before proceeding to the main proof, let us briefly explain the main idea of our proof and the difference with \cite{hwz}. Indeed, in ~\cite[Proposition~4.2]{hwz}, it is critical for the authors to establish the uniform estimate
\[
 \sup_{n\in\mathbb N}\|v^n\|_{C^2(\mathbb R^d)}<\infty,
\]
which is used to obtain the local uniform convergence
\((v^n,Dv^n,D^2v^n)\longrightarrow(v^*,Dv^*,D^2v^*)\).
This enables them to identify $v^*=\sup_n v^n$ as the optimal value function by passing to the limit in the policy evaluation equation.

In our setting, as the diffusion term is controlled, the Gibbs policy becomes
 $\pi_{n+1}(z)=G(z,Du_n(z),D^2u_n(z))$, which further
leads to the second-order term in the policy evaluation equation of the form 
\[
 \operatorname{tr}\bigl(A^{G(z,Du_n,D^2u_n)}(z)D^2u_{n+1}\bigr).
\]
It is very difficult to obtain convergence of the above term due to the presence of Hessian, see also~\cite[Section 4.5]{hwz}. %the dependence on the Hessian prevents the reduction in derivative order used in their approach.
Consequently, instead of directly establishing the convergence
\[
 \begin{gathered}
 D^2u_n\longrightarrow D^2\underline u,\qquad
 H(z,Du_n,D^2u_n)\longrightarrow H(z,D\underline u,D^2\underline u),
 \end{gathered}
\]
where $\underline u=\sup_n u_n$, one possible approach to identify $\underline u$ with the optimal value function is the standard stability and comparison results for viscosity solutions~\cite[Section~6]{cil}. As the iterates satisfy the equation
\[
 -\partial_tu_n-H(z,Du_n,D^2u_n)=-R_n,
\]
where $R_n$ is the residual term and the precise definition will be given in Proposition \ref{prop:local}. The difficulty of this approach is that one needs the locally uniform convergence to zero of $R_n$, while one can only obtain $ R_n\longrightarrow0 \ \text{locally in measure}$, see e.g. Proposition~\ref{prop:local}(i).
%\[
% R_n\longrightarrow0\qquad\text{locally in measure}.
%\]

We therefore take a different approach to establish the supersolution property of viscosity of $\underline u$. Instead of the uniform $C^2$ estimates, we only establish the weaker estimate
\[
 \sup_n\int_K (|Du_n|+|D^2u_n|)^\gamma\,dz<\infty
\]
for some sufficiently small $\gamma\in(0,1)$ and every compact subset $K$. Combined with the entropy bound in Lemma~\ref{lem:gibbs-entropy}, this provides the integrability needed to apply the parabolic Aleksandrov--Bakelman--Pucci estimate and establish the viscosity supersolution property in Proposition~\ref{prop:local}(iii).

Using comparison arguments in Lemma~\ref{lem:identify}, we can obtain that
 $\underline u\le U\le\overline U\le\underline u$, hence $\underline u=U$.
Above $\overline U$ denotes the upper semicontinuous envelope of $U$. Finally, we can further lift the regularity of $U$ directly from the HJB equation in Section~\ref{sec:basic-verification}, which finishes the proof.

In what follows, we first show that the policy iteration is well defined, and then prove its convergence and verify the limiting feedback policy.

\subsection{Gibbs feedbacks and stopped policy evaluation}\label{sec:stopped-evaluation}

Let $\Omega\subseteq\R^\ell$ be open and $Q=(0,T)\times\Omega$. Define
\[
 \Sigma_Q=(\{T\}\times\overline\Omega)\cup((0,T)\times\partial\Omega),
 \qquad \Sigma_\Omega=\Sigma_Q\cup(\{0\}\times\partial\Omega).
\]
For the process $X$ with initial condition $(t,x)\in Q$, set
$\zeta=T\wedge\inf\{s\ge t:X_s\notin\Omega\}$.
The Gibbs variational formula yields
\begin{equation}
 H(z,D_xw,D_x^2w)
 =\lambda\log\int_{\mathsf A}
     \exp\!\left(\frac{\mathcal L^a w(z)+f(z,a)}{\lambda}\right)m(da),
 \label{eq:H}
\end{equation}
Using \eqref{eq:G} in the definition of entropy gives
\begin{equation}
 \lambda\KL\bigl(\nu\|G(z,D_xw,D_x^2w)\bigr)
 = H(z,D_xw,D_x^2w)
   -\bigl(\mathcal L^\nu w(z)+f^\nu(z)-k(\nu)\bigr).
 \label{eq:identity}
\end{equation}

The next lemma proves the regularity of averaged coefficients under the Gibbs policy and the uniqueness of the stopped state law.

\begin{lemma}%[Regularity of the averaged coefficients and uniqueness of the stopped state law]
\label{lem:gibbs-reg}
Assume the coefficient conditions in {\rm(H1)--(H2)} on $Q$. Let
$w\in C_{\rm loc}^{1+\alpha'/2,\,2+\alpha'}(Q)$, $\alpha'>0$, and
$\pi(z)=G(z,D_xw(z),D_x^2w(z))$ for $\lambda>0$. Then, with
$\gamma=\min\{\alpha',\alpha\}$,
\begin{equation*}
 b^\pi,A^\pi,f^\pi,k(\pi)\in C_{\rm loc}^{\gamma/2,\,\gamma}(Q),
 \qquad \kappa I\le A^\pi\le K_A I.
\end{equation*}
For each $(t,x)\in Q$, the stopped weak state law
$\mathbb P\circ(X_{\cdot\wedge\zeta})^{-1}$ under $\pi$ is unique.
\end{lemma}

\begin{proof}[Proof of Lemma~\ref{lem:gibbs-reg}]

Fix a compact cylinder $K$ contained in $Q$. Since the coefficients and the derivatives of $w$ are bounded on $K$,
$|\mathcal L^a w(z)+f(z,a)|\le C_K$ for $(z,a)\in K\times\mathsf A$.
Using {\rm(H1)} yields
\begin{equation*}
\begin{aligned}
 &\; \big|\mathcal L^a w(z)+f(z,a)-\mathcal L^a w(z')-f(z',a)\big|\\
 \le &\; C_K\big(\rho(z,z')^\alpha+
                  |D_xw(z)-D_xw(z')|+|D_x^2w(z)-D_x^2w(z')|\big)
\\
 \le &\; C_K\rho(z,z')^\gamma .
\end{aligned}
\end{equation*}
Here $z,z'\in K$, $a\in\mathsf A$, and $C_K$ may change from line
to line. In the Gibbs formula
\begin{equation*}
 \frac{d\pi(z)}{dm}(a)=
 \frac{\exp((\mathcal L^a w(z)+f(z,a))/\lambda)}
      {\displaystyle\int_{\mathsf A}
             \exp((\mathcal L^{a'} w(z)+f(z,a'))/\lambda)\,m(da')},
\end{equation*}
both the numerator and denominator belong to
$[e^{-C_K/\lambda},e^{C_K/\lambda}]$. By the mean value theorem,
\begin{equation*}
\begin{aligned}
 &\; \big|\exp((\mathcal L^a w(z)+f(z,a))/\lambda)
      -\exp((\mathcal L^a w(z')+f(z',a))/\lambda)\big|\\
 \le &\; \frac{e^{C_K/\lambda}}{\lambda}
        \big|\mathcal L^a w(z)+f(z,a)-\mathcal L^a w(z')-f(z',a)\big|
\\
 \le &\; C_{K,\lambda}\rho(z,z')^\gamma .
\end{aligned}
\end{equation*}
The same bound applies to the difference of the denominators by
integration against $m$. 
% For positive $v,v'$, the identity
% $u/v-u'/v'=(u-u')/v+u'(v'-v)/(vv')$ now gives
Therefore,
\begin{equation*}
 e^{-2C_K/\lambda}\le\frac{d\pi(z)}{dm}(a)\le e^{2C_K/\lambda},
 \qquad
 \left|\frac{d\pi(z)}{dm}(a)-\frac{d\pi(z')}{dm}(a)\right|
 \le C_{K,\lambda}\rho(z,z')^\gamma .
\end{equation*}
For $q=b,A,$ or $f$, it follows that
\begin{align*}
 |q^\pi(z)-q^\pi(z')|
 &\le\sup_{a\in\mathsf A}|q(z,a)-q(z',a)|
   +\|q\|_\infty\int_{\mathsf A}
       \left|\frac{d\pi(z)}{dm}(a)-\frac{d\pi(z')}{dm}(a)\right|m(da)\\
 &\le C_{K,\lambda}\rho(z,z')^\gamma .
\end{align*}
For $u \in [e^{-2C_K/\lambda},e^{2C_K/\lambda}]$,
we have $|(u\log u)'|\le 1+2C_K/\lambda$. If follows that
\begin{align*}
 |k(\pi)(z)-k(\pi)(z')|
 &\le\lambda(1+2C_K/\lambda)\int_{\mathsf A}
       \left|\frac{d\pi(z)}{dm}(a)-\frac{d\pi(z')}{dm}(a)\right|m(da)
 \le C_{K,\lambda}\rho(z,z')^\gamma .
\end{align*}
By averaging under $\pi(z)$, we have $\kappa I\le A^\pi\le K_A I$.
The averaged coefficients are bounded and locally H\"older, so the
martingale problem is well posed in $Q$.
Then localization up to $\zeta$ proves uniqueness of $\mathbb P\circ(X_{\cdot\wedge\zeta})^{-1}$.
\end{proof}

The next estimate controls the expected entropy penalty.

\begin{lemma}%[Integrability of accumulated entropy]
\label{lem:stopped-budget}
Assume $\|b^\pi\|_\infty+\|A^\pi\|_\infty+\|f^\pi\|_\infty<\infty$. Let
\[
 w\in C^{1,2}(Q)\cap C_b([0,T]\times\overline\Omega),
 \qquad
 (\partial_t+\mathcal L^\pi)w+f^\pi=k(\pi)+R \quad\text{on }Q,
 \qquad k(\pi),R\ge0.
\]
Then
\begin{equation*}
 \sup_{(t,x)\in Q}\E_{t,x}^{\pi}\int_t^\zeta k(\pi)(s,X_s)\,ds<\infty .
\end{equation*}

\end{lemma}

\begin{remark}\label{rem:stopped-gain}
Let $w,f^\pi,k(\pi)$, and $R$ be as in Lemma~\ref{lem:stopped-budget}.
With a bounded Borel payoff $\widetilde h$ on $\Sigma_\Omega$, we define
\[
 \widetilde w(t,x):=\E_{t,x}^{\pi}\!\left[\widetilde h(\zeta,X_\zeta)
              +\int_t^\zeta(f^\pi-k(\pi))(s,X_s)\,ds\right].
\]
Applying It\^o's formula to $w$ up to $\zeta$ gives
\begin{equation}\label{eq:stopped-gain-shared}
 \widetilde w(t,x)-w(t,x)
 =\E_{t,x}^{\pi}\!\left[\int_t^\zeta R(s,X_s)\,ds
                 +(\widetilde h-w)(\zeta,X_\zeta)\right].
\end{equation}
We use \eqref{eq:stopped-gain-shared} to prove monotonicity of the iterated
value functions, both with a fixed stopping payoff and when the continuation
value is updated.
\end{remark}

\begin{proof}[Proof of Lemma~\ref{lem:stopped-budget}]
Choose smooth bounded open sets $\Omega_i$ with $\bigcup_i\Omega_i=\Omega$,
where $\overline{\Omega_i}$ is a compact subset of $\Omega_{i+1}$ and
$\overline{\Omega_{i+1}}$ is a compact subset of $\Omega$. Take an increasing sequence of $T_i\uparrow T$
with $T_i<T$.
For $i$ large enough that $x\in\Omega_i$ and $t<T_i$, set the stopping times
\[
 \zeta_i=T_i\wedge\inf\{s\ge t:X_s\notin\Omega_i\}.
\]
For each path on $t\le u<\zeta$, the path $X_{[t,u]}$ is a
compact subset of $\Omega$, so $u\le\zeta_i$ for all sufficiently large $i$.
Since $\zeta_i\le\zeta$ and $\zeta_i\le\zeta_{i+1}$, we have
$\zeta_i\uparrow\zeta$ almost surely. The stochastic integral
\begin{equation*}
 \int_t^{\zeta_i}D_xw(s,X_s)(2A^\pi(s,X_s))^{1/2}\,dW_s
\end{equation*}
is square integrable and has mean zero, since
\[
 \E_{t,x}^{\pi}\int_t^{\zeta_i}
     |D w(s,X_s)(2A^\pi(s,X_s))^{1/2}|^2\,ds
 \le (T_i-t)\sup_{[t,T_i]\times\overline{\Omega_i}}
          |D w(2A^\pi)^{1/2}|^2<\infty .
\]
Apply It\^o's formula to $w(s,X_s)$ up to $\zeta_i$.
Taking expectations and substituting
$(\partial_t+\mathcal L^\pi)w=k(\pi)+R-f^\pi$ yields
\[
 \E_{t,x}^{\pi}\int_t^{\zeta_i}(k(\pi)+R)(s,X_s)\,ds
 =\E_{t,x}^{\pi}\!\left[w(\zeta_i,X_{\zeta_i})
       +\int_t^{\zeta_i} f^\pi(s,X_s)\,ds\right]-w(t,x).
\]
As $i\to\infty$,
\begin{gather*}
 \int_t^{\zeta_i}(k(\pi)+R)(s,X_s)\,ds
       \uparrow \int_t^\zeta(k(\pi)+R)(s,X_s)\,ds,\\
 w(\zeta_i,X_{\zeta_i})\to w(\zeta,X_\zeta),\qquad
 \left|\int_{\zeta_i}^{\zeta} f^\pi(s,X_s)\,ds\right|
   \le\|f^\pi\|_\infty(\zeta-\zeta_i)\to0 .
\end{gather*}
By monotone convergence theorem and
bounded convergence theorem, we have
\begin{equation}\label{eq:stopped-budget-shared}
 \begin{aligned}
 \E_{t,x}^{\pi}\int_t^\zeta (k(\pi)+R)(s,X_s)\,ds
 &=\E_{t,x}^{\pi}\!\left[w(\zeta,X_\zeta)+
                 \int_t^\zeta f^\pi(s,X_s)\,ds\right]-w(t,x)\\
 &\le 2\|w\|_\infty+(T-t)\|f^\pi\|_\infty .
 \end{aligned}
\end{equation}
Since $R\ge0$, this proves the bound for the expected entropy.

\end{proof}

We use these properties to identify the stopped payoff with the solution of a linear PDE.

\begin{lemma}%[Classical policy evaluation up to a stopping time]
\label{lem:stopped-eval}
Let $h\in C_b([0,T]\times\overline\Omega)$ and assume the conclusions on the coefficients in Lemma~\ref{lem:gibbs-reg} for some $\gamma\in(0,1)$:
\[
 b^\pi,A^\pi,f^\pi,k(\pi)\in C_{\rm loc}^{\gamma/2,\,\gamma}(Q),
 \qquad
 \kappa I\le A^\pi\le K_A I.
\]
Assume $\|b^\pi\|_\infty+\|f^\pi\|_\infty<\infty$ and
\[
 C_k:=\sup_{(t,x)\in Q}\E_{t,x}^{\pi}\int_t^\zeta k(\pi)(s,X_s)\,ds<\infty.
\]
Define
\begin{equation*}
 v(t,x):=\E_{t,x}^{\pi}\!\left[h(\zeta,X_\zeta)
             +\int_t^\zeta(f^\pi-k(\pi))(s,X_s)\,ds\right].
\end{equation*}
Then:
\begin{enumerate}[label=(\roman*)]
\item
\begin{equation*}
 \|v\|_\infty\le \|h\|_\infty+T\|f^\pi\|_\infty+C_k,\qquad
 v\in C_{\rm loc}^{1+\gamma/2,\,2+\gamma}(Q).
\end{equation*}
\item
\begin{equation}\label{eq:stopped-eval-pde}
 (\partial_t+\mathcal L^\pi)v+f^\pi-k(\pi)=0\quad\text{in }Q.
\end{equation}
If $v$ extends continuously to the closure with $v=h$ on $\Sigma_\Omega$,
then $v$ is the unique bounded classical solution of \eqref{eq:stopped-eval-pde}.
\end{enumerate}
\end{lemma}

\begin{proof}[Proof of Lemma~\ref{lem:stopped-eval}]

Use $\Omega_i$, $T_i$ and $\zeta_i$ from the proof of
Lemma~\ref{lem:stopped-budget}, and take $s_i\downarrow0$ with $0<s_i<T_i$. On $Q_i=(s_i,T_i)\times\Omega_i$,
consider
\[
 \begin{cases}
 (\partial_t+\mathcal L^\pi)v_i+f^\pi-k(\pi)=0&\text{in }Q_i,\\
 v_i=h &\text{on }([s_i,T_i]\times\partial\Omega_i)
                 \cup(\{T_i\}\times\overline{\Omega_i}).
 \end{cases}
\]
The coefficients and $f^\pi-k(\pi)$ are H\"older on $\overline Q_i$, $\mathcal L^\pi$ is uniformly elliptic,
and $h$ is continuous, so the linear parabolic Dirichlet problem admits a solution $v_i\in C^{1,2}(Q_i)\cap C(\overline Q_i)$ by \cite{lieberman}. Apply
\eqref{eq:stopped-budget-shared} to $v_i$ on $Q_i$ with $R=0$ and stop
$\zeta_i$. As $v_i(\zeta_i,X_{\zeta_i})=h(\zeta_i,X_{\zeta_i})$,
\begin{align*}
 v_i(t,x)&=\E_{t,x}^{\pi}\!\left[h(\zeta_i,X_{\zeta_i})
          +\int_t^{\zeta_i}(f^\pi-k(\pi))(s,X_s)\,ds\right],\\
 \|v_i\|_\infty&\le\|h\|_\infty+T\|f^\pi\|_\infty+C_k .
\end{align*}
For a fixed $(t,x)\in Q$,
\begin{align*}
 |v_i(t,x)-v(t,x)|
 &\le \E_{t,x}^{\pi}|h(\zeta_i,X_{\zeta_i})-h(\zeta,X_\zeta)|\\
 &\quad+\|f^\pi\|_\infty\E_{t,x}^{\pi}(\zeta-\zeta_i)
           +\E_{t,x}^{\pi}\int_{\zeta_i}^{\zeta}k(\pi)(s,X_s)\,ds
 \longrightarrow0,\qquad\text{as }i\to\infty.
\end{align*}
We use bounded convergence theorem and $\zeta_i\uparrow\zeta$ for the first two terms.
The last term converges to $0$ by monotone convergence theorem.

Fix compact cylinders $K$ and $K'$ with $K\subset\operatorname{int}(K')$
and $K'\subset Q_i$ for all sufficiently large $i$.
The interior Schauder estimate gives
\[
 \|v_i\|_{C^{1+\gamma/2,\,2+\gamma}(K)}
 \le C_{K,K'}\bigl(\|v_i\|_{L^\infty(K')}
            +\|f^\pi-k(\pi)\|_{C^{\gamma/2,\,\gamma}(K')}\bigr),
 \qquad C_{K,K'}\ \text{independent of }i.
\]
Thus a subsequence converges in $C^{1,2}(K)$. 
We can identify the pointwise limit with $v$ by the uniform convergence of $v_i$ to $v$ on $K$,
so along this subsequence
\[
 (v_i,\partial_t v_i,Dv_i,D^2v_i)
 \longrightarrow (v,\partial_t v,Dv,D^2v)
 \qquad\text{uniformly on }K .
\]
Passing to the limit in the evaluation equations and the uniform
H\"older estimates on $K$ shows that $v$ satisfies
\eqref{eq:stopped-eval-pde} and inherits the same local H\"older regularity.
For uniqueness, apply \eqref{eq:stopped-gain-shared} to any
bounded classical solution $w$ with $R=0$ and
$\widetilde h=h|_{\Sigma_\Omega}=w|_{\Sigma_\Omega}$,
then $v-w=0$ on $Q$.
\end{proof}
\subsection[Well-posedness of the iteration]{Well-posedness of the iteration}\label{sec:proof-basic}

\paragraph{Proof of Theorem~\ref{thm:main}(i).}\label{par:first-localization}
To extend the result to $t=0$, we extend the value of coefficients at $t=0$ to a time interval $(-\delta,0)$, for some $\delta>0$.
Then the assumptions are preserved. 
% By backward evaluation from $T$,
% the extended iterates and updates restrict to the original ones for
% $t\ge0$.

Take $M_0=\|g\|_\infty+T\|f\|_\infty$, we can derive the following estimate by the boundedness of the drift and covariance:
\begin{equation}\label{eq:terminal-state-estimate}
 \sup_\nu\E^\nu_{t,x}\sup_{t\le s\le T}|X_s-x|^2\le C_T(T-t), \qquad
 \sup_\nu\left|\E^\nu_{t,x}\int_t^T f^{\nu_s}(s,X_s)\,ds\right|
        \le (T-t)\|f\|_\infty .
\end{equation}
Start from $\pi_0=m$, then $k(m)=0$ and
\[
 u_0=J(\cdot;m),\qquad
 \|u_0\|_\infty\le M_0,\qquad
 \lim_{\substack{(t,x)\to(T,x_0)\\t<T}}u_0(t,x)=g(x_0).
\]
By {\rm(H1)--(H2)}, the averaged coefficients under $m$ are parabolically
$\alpha$-H\"older and $A^m$ is uniformly elliptic. Take  $\gamma=\alpha$, $h(s,y)=g(y)$ and
$\zeta=T$,
we can apply Lemma~\ref{lem:stopped-eval} to show that $u_0$ solves \eqref{eq:eval} and belongs to
$C_{\rm loc}^{1+\alpha/2,\,2+\alpha}$.

Suppose $u_n$ is a bounded solution of \eqref{eq:eval}, continuous
up to $T$, with $u_n\in C_{\rm loc}^{1+\alpha/2,\,2+\alpha}$.
By Lemma~\ref{lem:gibbs-reg}, the stopped law under
$\pi_{n+1}$ is unique, and the averaged coefficients and $k(\pi_{n+1})$
are locally parabolically $\alpha$-H\"older.

By \eqref{eq:identity} and \eqref{eq:eval},
$(\partial_t+\mathcal L^{\pi_{n+1}})u_n+f^{\pi_{n+1}}=k(\pi_{n+1})+R_n$,
where $R_n=\lambda\KL(\pi_n\|\pi_{n+1})\ge0$.
Applying Lemma~\ref{lem:stopped-budget} with $w=u_n$, $\pi=\pi_{n+1}$
and $\zeta=T$ yields
\[
 \sup_{(t,x)\in(0,T)\times\R^d}
 \E_{t,x}^{\pi_{n+1}}\int_t^T k(\pi_{n+1})(s,X_s)\,ds<\infty.
\]
Thus we define 
\[
 u_{n+1}(t,x):=\E_{t,x}^{\pi_{n+1}}\!\left[
 g(X_T)+\int_t^T(f^{\pi_{n+1}}-k(\pi_{n+1}))(s,X_s)\,ds
 \right].
\]
By \eqref{eq:stopped-gain-shared}, we have
\[
 u_{n+1}(t,x)-u_n(t,x)
 =\E_{t,x}^{\pi_{n+1}}\int_t^T R_n(s,X_s)\,ds.
\]
By induction and \eqref{eq:terminal-state-estimate}, as
$(t,x)\to(T,x_0)$ with $t<T$,
\begin{gather*}
 u_n(t,x)\to g(x_0),\qquad
 \E_{t,x}^{\pi_{n+1}}[g(X_T)]\to g(x_0),\\
 \left|\E_{t,x}^{\pi_{n+1}}\int_t^T f^{\pi_{n+1}}(s,X_s)\,ds\right|
 \le (T-t)\|f\|_\infty\to0.
\end{gather*}
It follows that the right-hand side of \eqref{eq:stopped-budget-shared} converges to zero
as $(t,x)\to(T,x_0)$. Since $R_n\ge0$, we can derive that the expectation of the entropy integral towards zero. Hence
\[
 \E_{t,x}^{\pi_{n+1}}\int_t^T k(\pi_{n+1})(s,X_s)\,ds\to0,
 \qquad u_{n+1}(t,x)\to g(x_0),
 \qquad\text{as }(t,x)\to(T,x_0),\ t<T.
\]
We can apply Lemma~\ref{lem:stopped-eval} with $\gamma=\alpha$,
$h(s,y)=g(y)$ and $\zeta=T$, it follows that $u_{n+1}=J(\cdot;\pi_{n+1})$
is the unique bounded classical solution of \eqref{eq:eval} at step $n+1$
and belongs to $C_{\rm loc}^{1+\alpha/2,\,2+\alpha}$.

Finally, we can show that $U\le M_0$ by boundedness of $f,g$ and
nonnegativity of the entropy penalty. Thus
\[
 -M_0\le u_0\le u_n\le u_{n+1}\le U\le M_0.
\]
This closes the induction.

\subsection{Local residual estimates and the supersolution property}\label{sec:local-residual}

We can show that the entropy penalty of the Gibbs policy grows at most logarithmically in the gradient and Hessian terms.

\begin{lemma}%[Entropy bound for the Gibbs update]
\label{lem:gibbs-entropy}
Suppose (H1) and (H3)(b) hold and fix some $\lambda>0$.
Then for every $(t,x,p,M)$, we have
\begin{equation}
 0\le\lambda\KL(G(t,x,p,M)\|m)
 \le C_\lambda+\frac{\lambda k}{\beta}\log(1+|p|+|M|),
 \label{eq:log}
\end{equation}
where $C_\lambda$ is independent of $(t,x,p,M)$.
\end{lemma}

\begin{proof}[Proof of Lemma~\ref{lem:gibbs-entropy}]
Fix $(t,x,p,M)$ and set $s=|p|+|M|$ for notation simplicity. By continuity of coefficients assumed in (H3)(b) and compactness of $\mathsf A$, the map $a\mapsto b(t,x,a)\cdot p+\tr(A^a(t,x)M)$ attains its maximum $M_0$ at some $a_*$. Consider
$r=\min\{r_0,[1+L(1+s)]^{-1/\beta}\}$ and
$a\in B_{\mathsf A}(a_*,r)$, then the H\"older condtion in (H3)(b) yields
\[
 b(t,x,a)\cdot p+\tr(A^a(t,x)M)\ge M_0-Lsr^{\beta}\ge M_0-1.
\]
Restricting the integral in \eqref{eq:H} to $B=B_{\mathsf A}(a_*,r)$ gives
\[
 \exp\!\left(\frac{H(t,x,p,M)}{\lambda}\right)
 \ge m(B)\exp\!\left(\frac{M_0-1-\|f\|_\infty}{\lambda}\right)
 \ge cr^k\exp\!\left(\frac{M_0-1-\|f\|_\infty}{\lambda}\right).
\]
Hence $H(t,x,p,M)\ge M_0-1-\|f\|_\infty+\lambda\log(cr^k)$.
Taking $\nu=G(t,x,p,M)$ in \eqref{eq:identity}, we obtain
\begin{align*}
 \lambda\KL(G(t,x,p,M)\|m)
 &\le M_0+\|f\|_\infty-H(t,x,p,M)\\
 &\le 1+2\|f\|_\infty-\lambda\log c+\lambda k(-\log r).
\end{align*}
Finally, $1+L(1+s)\le(1+L)(1+s)$ gives
\[
 -\log r\le \max\{0,-\log r_0\}
          +\beta^{-1}\log(1+L)+\beta^{-1}\log(1+s).
\]
This proves \eqref{eq:log}.
\end{proof}

Recall from Section~\ref{sec:stopped-evaluation} that \(Q=(0,T)\times\Omega\),
with \(\Omega\) open in \(\mathbb R^\ell\). The next proposition uses local
residual estimates to show that the limit is a viscosity supersolution.

\begin{proposition}
\label{prop:local}
Assume (H1)--(H3) and fix $\lambda>0$.
Let $(w_n,\pi_n)_{n\ge0}$ satisfy the Gibbs update \eqref{eq:improve}
and the evaluation equation
\begin{equation}\label{eq:local-pi}
 \partial_t w_n+\mathcal L^{\pi_n}w_n+f^{\pi_n}-k_n=0
 \quad\text{in }Q,\qquad k_n=\lambda\KL(\pi_n\|m),
\end{equation}
with $\pi_0=m$ and $w_n\in C^{1,2}(Q)$. Suppose that
\[
 w_n\le w_{n+1},\qquad \sup_n\|w_n\|_{L^\infty(Q)}<\infty .
\]
Set $R_n:=\partial_t w_n+H(t,x,Dw_n,D^2w_n)$.
Then:
\begin{enumerate}[label=(\roman*)]
\item For every compact $K\subset Q$ and $\delta>0$,
\begin{equation*}
 |K\cap\{R_n>\delta\}|\longrightarrow0\qquad(n\to\infty).
\end{equation*}
\item For every compact $K\subset Q$ and $1\le p<\infty$,
\begin{equation*}
 \sup_n\|k_n\|_{L^p(K)}<\infty.
\end{equation*}
\item The pointwise limit $\underline w=\sup_n w_n$ is a viscosity
supersolution:
\[
 -\partial_t\underline w
   -H(t,x,D\underline w,D^2\underline w)\ge0
 \qquad\text{in }Q.
\]
\end{enumerate}
\end{proposition}

\begin{proof}[Proof of Proposition~\ref{prop:local}]
The Gibbs identity \eqref{eq:identity}, the update \eqref{eq:improve},
and the evaluation equation \eqref{eq:local-pi} yield
\[
 R_n=\lambda\KL(\pi_n\|\pi_{n+1})\ge0.
\]
\textit{(i)}
% We first show that the residual tends to zero locally in measure.
% We then bound the entropy costs uniformly in $n$, so that the
% sets where the residual is large can be treated in the next subsection.
All cylinders considered below are compactly contained in $Q$.
Let $d_n=w_{n+1}-w_n$. The Gibbs law $\pi_{n+1}$ maximizes the
Hamiltonian evaluated at $w_n$, so
\begin{gather*}
 H(t,x,Dw_n,D^2w_n)
    =\mathcal L^{\pi_{n+1}}w_n+f^{\pi_{n+1}}-k_{n+1},\\
 (\partial_t+\mathcal L^{\pi_{n+1}})w_n
    =R_n-f^{\pi_{n+1}}+k_{n+1},\\
 (\partial_t+\mathcal L^{\pi_{n+1}})w_{n+1}
    =-f^{\pi_{n+1}}+k_{n+1}.
\end{gather*}
Subtract the last two equations and use the bounded monotonicity of $(w_n)_{n\ge0}$ to obtain
\begin{equation}
 d_n\ge0,\qquad (\partial_t+\mathcal L^{\pi_{n+1}})d_n=-R_n,\qquad
 d_n(t,x)\longrightarrow0 ~\mbox{as}~ n \to \infty.
 \label{eq:gain-pde}
\end{equation}
% The first and last statements follow from the bounded monotonicity of
% $(w_n)$: at each $(t,x)$ both $w_n(t,x)$ and $w_{n+1}(t,x)$ tend to
% $\sup_j w_j(t,x)$.

To estimate $R_n$ with respect to Lebesgue measure, use Krylov's estimate \cite[Corollary~1.3]{krylov}. For an earlier
point $z_0=(t_0,x_0)$ and an interior subcylinder $Q'$ lying later in time,
the estimate has the form
\begin{equation}
 v\ge0,\quad (\partial_t+\mathcal L)v=-F\le0
 \quad\Longrightarrow\quad
 \int_{Q'} F^\gamma\le C v(z_0)^\gamma
 \quad(0<\gamma<\gamma_0).
 \label{eq:krylov}
\end{equation}
Here $\mathcal L$ is a diffusion generator with bounded drift and
bounded, uniformly elliptic second order coefficients. The constants $C$
depend only on the cylinder geometry, the coefficient bounds and the
ellipticity bounds. Therefore, for $\mathcal L^{\pi_{n+1}}$ these bounds are
independent of $n$. Choose finitely many pairs
$(z_i,Q'_i)$ of this form with a compact $K\subset\bigcup_{i=1}^{J}Q'_i$.
By \eqref{eq:gain-pde} and \eqref{eq:krylov},
\begin{gather}
 \int_K R_n^\gamma
 \le \sum_{i=1}^{J} C_i d_n(z_i)^\gamma\longrightarrow0,\notag\\
 |K\cap\{R_n>\delta\}|
 \le\delta^{-\gamma}\int_K R_n^\gamma\longrightarrow0
 \qquad(n\to\infty,\ \delta>0).
 \label{eq:measure}
\end{gather}

\medskip\noindent\textit{(ii)} To bound the entropy costs, 
% we first obtain an integral estimate
% for $Dw_n$ and $D^2w_n$. We modify the evaluation operator so
% that their norms enter its source with the same sign as the entropy
% cost, allowing a second application of \eqref{eq:krylov}.
we choose $C\ge\sup_n\|w_n\|_{L^\infty(Q)}$,
$F_0\ge\|f\|_\infty$, and set $v_n=C-w_n+F_0(T-t)$.
Then it follows that$v_n\ge0$, $\sup_n\|v_n\|_{L^\infty(Q)}<\infty$, and
\[
 (\partial_t+\mathcal L^{\pi_n})v_n
   = -F_0-(\partial_t+\mathcal L^{\pi_n})w_n
   = f^{\pi_n}-k_n-F_0.
\]
For a vector or matrix $M$, let $N(M)=M/|M|$ if $M\ne0$, and
$N(0)=0$. Define an auxiliary generator
$\widetilde{\mathcal L}_n$ by
\begin{gather*}
 \widetilde{\mathcal L}_n\psi
 =\widetilde b_n\cdot D\psi+\tr(\widetilde A_nD^2\psi),\\
 \widetilde b_n=b^{\pi_n}+\eps N(Dw_n),\qquad
 \widetilde A_n=A^{\pi_n}+\eps N(D^2w_n),
 \qquad 0<\eps<\kappa/2.
\end{gather*}
By construction, the norm of $N(D^2w_n)$ is at most one. Let $K_b$ be a uniform bound on $|b|$ from (H1). Consequently
\[
 (\kappa-\eps)I\le \widetilde A_n\le (K_A+\eps)I,
 \qquad |\widetilde b_n|\le K_b+\eps .
\]
Using $Dv_n=-Dw_n$ and $D^2v_n=-D^2w_n$, we obtain
\begin{align}
 (\widetilde{\mathcal L}_n-\mathcal L^{\pi_n})v_n
 &=\eps N(Dw_n)\cdot Dv_n
   +\eps\tr\bigl(N(D^2w_n)D^2v_n\bigr)\notag\\
 &=-\eps(|Dw_n|+|D^2w_n|),\notag\\
 (\partial_t+\widetilde{\mathcal L}_n)v_n
 &=f^{\pi_n}-k_n-F_0-\eps(|Dw_n|+|D^2w_n|)\notag\\
 &\le-k_n-\eps(|Dw_n|+|D^2w_n|).
 \label{eq:aux-source}
\end{align}
Set $F_n=-(\partial_t+\widetilde{\mathcal L}_n)v_n$. We use Krylov's estimate
\eqref{eq:krylov} on a finite cover of $K$, where $\gamma$ is
small enough for both families of coefficients. Since the finite cover, the constants $C_i$ are independent of $n$ and $\sup_n\|v_n\|_{L^\infty(Q)}<\infty$., we obtain
\begin{gather}
 \int_K (|Dw_n|+|D^2w_n|)^\gamma
 \le\eps^{-\gamma}\int_K F_n^\gamma
 \le\eps^{-\gamma}\sum_{i=1}^J C_i v_n(z_i)^\gamma ,\notag\\
 \sup_n\int_K (|Dw_n|+|D^2w_n|)^\gamma<\infty .
 \label{eq:lowjets}
\end{gather}

Under (H3)(a), the entropy estimate follows from
\[
 k_n\le\lambda\sum_{i:\,\pi_n(\{a_i\})>0}
        \pi_n(\{a_i\})\log\frac{1}{m(\{a_i\})}
     \le\lambda\log\frac{1}{\min_i m(\{a_i\})}.
\]
Under (H3)(b), we apply Lemma~\ref{lem:gibbs-entropy} to $\pi_n$ at $\lambda$ with the derivatives of $w_{n-1}$, as in
\eqref{eq:improve}. For $n\ge1$ and
set $s=|Dw_{n-1}(t,x)|+|D^2w_{n-1}(t,x)|$ for simplicity, we can obtain from \eqref{eq:log} that
\[
 k_n(t,x)\le C+\frac{\lambda k}{\beta}\log(1+s)
 \le \left(C+\frac{\lambda k}{\beta}\right)[1+\log(1+s)].
\]
Here $k$ and $\beta$ are fixed by
(H3)(b). For any $1\le p<\infty$ and the $\gamma>0$ from
\eqref{eq:lowjets}, together with $[1+\log(1+s)]^p\le C_{p,\gamma}(1+s^\gamma)$
for all $s\ge0$, we can derive that
\begin{align*}
 \int_K k_n^p
 &\le \left(C+\frac{\lambda k}{\beta}\right)^p C_{p,\gamma}
   \left[|K|+\int_K
       (|Dw_{n-1}|+|D^2w_{n-1}|)^\gamma\right].
\end{align*}
By \eqref{eq:lowjets}, the right hand side is bounded independently
of $n$. With $k_0=0$ and the bound under (H3)(a), this proves
\begin{equation}
 \sup_{n\ge0}\|k_n\|_{L^p(K)}<\infty
 \qquad(1\le p<\infty).
 \label{eq:entp}
\end{equation}

\medskip\noindent\textit{(iii)}
Set $\underline w=\sup_n w_n$, which is bounded and lower semicontinuous.
Suppose that there exists a $\phi\in C^{1,2}$ that touches $\underline w$ from below at
$z_0=(t_0,x_0)\in Q$ and for some $\delta>0$,
\[
 [\partial_t\phi+H(t,x,D\phi,D^2\phi)](z_0)>4\delta .
\]
Set $\nu=G(z_0,D\phi(z_0),D^2\phi(z_0))$. By \eqref{eq:identity}, we have
\[
 [(\partial_t+\mathcal L^\nu)\phi+f^\nu](z_0)-\lambda\KL(\nu\|m)>4\delta .
\]
We first choose $h,r>0$ so that the closed cylinder
$Q_0=[t_0,t_0+h]\times\overline B_r(x_0)$ lies in the test neighborhood of $z_0$
in $Q$, with $\underline w\ge\phi$ on $Q_0$. By continuity, we then
shrink $h,r$ so that
\[
 (\partial_t+\mathcal L^\nu)\phi+f^\nu
     -\lambda\KL(\nu\|m)\ge3\delta
 \qquad\text{on }Q_0 .
\]
Define $v_n=w_n-\phi$ and $E_n=Q_0\cap\{R_n>\delta\}$. By the definition
of $H$, we can derive that 
\[
 (\partial_t+\mathcal L^\nu)w_n+f^\nu
     -\lambda\KL(\nu\|m)\le R_n.
\]
Subtracting the two inequalities, we obtain
\[
 (\partial_t+\mathcal L^\nu)v_n\le R_n-3\delta\le-2\delta
 \qquad\text{on }Q_0\setminus E_n .
\]
On the other hand, we use the evaluation equation \eqref{eq:local-pi} on $E_n$, :
\[
 (\partial_t+\mathcal L^{\pi_n})v_n
 = k_n-f^{\pi_n}-(\partial_t+\mathcal L^{\pi_n})\phi
 \le C_0+k_n,
\]
with
\[
 C_0=\|f\|_\infty
     +\|\partial_t\phi\|_{L^\infty(Q_0)}
     +K_b\|D\phi\|_{L^\infty(Q_0)}
     +\sqrt{\ell}\,K_A\|D^2\phi\|_{L^\infty(Q_0)}.
\]
Indeed, $A^{\pi_n}\le K_AI$
implies $|A^{\pi_n}|_F\le\sqrt{\ell}\,K_A$. Set $L_n=\partial_t+\mathcal L^{p_n}$,
with $p_n=\nu$ on $Q_0\setminus E_n$ and $p_n=\pi_n$ on $E_n$.
Combining the two inequalities and applying H\"older's inequality with
$p>\ell+1$ gives
\begin{gather}
 L_nv_n\le-2\delta+e_n,\\
 e_n=(C_0+2\delta+k_n)\ind_{E_n},\\
 \|e_n\|_{L^{\ell+1}(Q_0)}
 \le \|C_0+2\delta+k_n\|_{L^p(Q_0)}
       |E_n|^{1/(\ell+1)-1/p}
 \longrightarrow0 \qquad(n\to\infty).
 \label{eq:bad}
\end{gather}
For fixed $\delta>0$, \eqref{eq:entp} bounds $\|C_0+2\delta+k_n\|_{L^p(Q_0)}$
uniformly in $n$, and \eqref{eq:measure} implies $|E_n|^{1/(\ell+1)-1/p}\to0$ as $n\to\infty$.

The parabolic boundary of $Q_0$ for $L_n$ is
\[
 \partial_p Q_0=([t_0,t_0+h]\times\partial B_r(x_0))
          \cup(\{t_0+h\}\times\overline B_r(x_0)).
\]
Set $\psi(t,x)=(t_0+h-t)(r^2-|x-x_0|^2)$, so that
$\psi=0$ on $\partial_p Q_0$ and $\psi(z_0)=hr^2$. Since
\begin{gather*}
 \partial_t\psi=-(r^2-|x-x_0|^2),\qquad
 D\psi=-2(t_0+h-t)(x-x_0),\qquad
 D^2\psi=-2(t_0+h-t)I,
\end{gather*}
the bounds $|b^{p_n}|\le K_b$ and $\kappa I\le A^{p_n}\le K_AI$
from (H1)--(H2) give
\[
 |L_n\psi|\le r^2+2K_bhr+2h\ell K_A\qquad\text{on }Q_0 .
\]
For $c_\psi=(1+r^2+2K_bhr+2h\ell K_A)^{-1}$, let $q_n=v_n-c_\psi\delta\psi$.
Then
\[
 L_nq_n=L_nv_n-c_\psi\delta L_n\psi
       \le-2\delta+e_n+c_\psi\delta|L_n\psi|
       \le-\delta+e_n\le e_n .
\]
It follows that $L_n(\inf_{\partial_p Q_0}q_n-q_n)\ge-e_n$, and
$\inf_{\partial_p Q_0}q_n-q_n\le0$ on $\partial_p Q_0$.
We then apply the parabolic Aleksandrov--Bakelman--Pucci estimate \cite{lieberman}
on $Q_0$ with the same constant $C_{\rm ABP}$
for every $n$, as the bounds on $b^{p_n}$ and $A^{p_n}$ above are
uniform in $n$. For $t_0<t<t_0+h$, the ABP estimate yields
\[
 \inf_{\partial_p Q_0}q_n-q_n(t,x_0)
 \le C_{\rm ABP}\|e_n\|_{L^{\ell+1}(Q_0)}.
\]
By continuity of $q_n$, the same inequality holds at $z_0$ as $t\downarrow t_0$.
Since $q_n=v_n$ on $\partial_p Q_0$ and $q_n(z_0)=v_n(z_0)-c_\psi\delta hr^2$, we obtain
\begin{equation}
 v_n(z_0)\ge \inf_{\partial_p Q_0}v_n+c_\psi\delta hr^2
             -C_{\rm ABP}\|e_n\|_{L^{\ell+1}(Q_0)} .
 \label{eq:abp}
\end{equation}

For $\eta>0$, the relatively open sets
$\{z\in\partial_p Q_0:v_n(z)>-\eta\}$ increase in $n$ and cover
$\partial_p Q_0$, because $v_n\uparrow\underline w-\phi\ge0$.
By compactness, $\inf_{\partial_p Q_0}v_n\ge-\eta$ for all sufficiently
large $n$. Take $\eta=c_\psi\delta hr^2/4$.
By \eqref{eq:bad}, for all sufficiently large $n$ we also have
$C_{\rm ABP}\|e_n\|_{L^{\ell+1}(Q_0)}\le\eta$. Substituting both bounds into \eqref{eq:abp}, we obtain
\[
 v_n(z_0)\ge c_\psi\delta hr^2-2\eta=\tfrac12c_\psi\delta hr^2>0,
\]
contradicting $v_n(z_0)\to\underline w(z_0)-\phi(z_0)=0$ as $n\to\infty$.
\end{proof}

\subsection[Convergence to the value function]{Convergence to the value function}\label{sec:identification}

Recall that 
$\Sigma_Q=(\{T\}\times\overline\Omega)\cup((0,T)\times\partial\Omega)$.
The exit time \(\zeta\) allows us to treat the problem before absorption in Section~\ref{sec:abs-limits} with the same argument.
For a stopping payoff $h$ on $\Sigma_Q$, we define the corresponding weak
control value by
\[
 V(t,x):=\sup_\nu\E^\nu_{t,x}\!\left[
 h(\zeta,X_\zeta)+\int_t^\zeta
 \bigl(f^{\nu_s}(s,X_s)-k(\nu_s)\bigr)\,ds\right],
\]
where the supremum is taken over admissible weak controls. Let $H$ be the
entropy-regularized Hamiltonian associated with $V$.

For a bounded function
$v$ on $Q$, we use the notation $\overline v$ for its upper semicontinuous envelope:
\[
 \overline v(t,x)=\limsup_{\substack{(s,y)\to(t,x)\\(s,y)\in Q}}v(s,y).
\]

We can show that a boundary inequalities allows us to compare the supersolution with the weak control value.

\begin{lemma}%[Identification with the weak control value]
\label{lem:identify}
Let $\underline w$ be a bounded viscosity supersolution of
\[
 -\partial_t w-H(t,x,Dw,D^2w)=0\qquad\text{in }Q.
\]
Assume that $\underline w\le V$ on $Q$ and that, for every
$(t_0,x_0)\in\Sigma_Q$,
\[
 \limsup_{\substack{(t,x)\to(t_0,x_0)\\(t,x)\in Q}}V(t,x)
 \le h(t_0,x_0)
 \le
 \liminf_{\substack{(t,x)\to(t_0,x_0)\\(t,x)\in Q}}\underline w(t,x).
\]
Then $\overline V=V=\underline w$ on $Q$, and $V$ is the unique bounded
continuous viscosity solution with boundary values $h$ on $\Sigma_Q$.
\end{lemma}

\begin{remark}\label{rem:terminal-inequalities}
Suppose $\Omega=\R^\ell$, $h(T,\cdot)=g$, and $\underline w\ge w_0$,
where $w_0$ is the value function for the reference policy $m$.
By \eqref{eq:terminal-state-estimate}, the boundedness and continuity of \(g\), and \(k\ge0\), we have
\(\limsup_{(t,x)\to(T,x_0)}V(t,x)\le g(x_0)\).
The lower bound follows from \(w_0(t,x)\to g(x_0)\).
\end{remark}

\begin{proof}[Proof of Lemma~\ref{lem:identify}]
We first show that $\overline V$ is a viscosity subsolution.

\medskip
\noindent\textit{The upper dynamic programming inequality.}
Fix an admissible weak control $\nu$ starting from $(t,x)$. Recall that $\zeta=T\wedge\inf\{s\ge t:X_s\notin\Omega\}$. Consider a cylinder
$Q'$ containing $(t,x)$ whose closure is contained in $Q$. Define
\[
 \tau=\inf\{s\ge t:(s,X_s)\notin Q'\}.
\]
Then $\tau<\zeta$. We use $J(t,x;\nu)$ for the payoff of $\nu$ and split $J(t,x;\nu)$ at $\tau$ yield
\[
 J(t,x;\nu)=\mathbb E^\nu_{t,x}\!\left[
   \int_t^\tau(f^{\nu_s}-k(\nu_s))\,ds+
   \mathbb E^\nu_{t,x}\!\left[
     \left.\int_\tau^{\zeta}(f^{\nu_s}-k(\nu_s))\,ds+h(\zeta,X_{\zeta})
     \,\right|\,\mathcal F_\tau\right]\right].
\]
Given $\mathcal F_\tau$, let us consider the joint conditional law of the state
and the relaxed control measure $ds\,\nu_s(da)$ after $\tau$. Under this
law, for each $\varphi\in C_c^2(\R^\ell)$, we can show that
\[
 \varphi(X_{s\wedge\zeta})-\varphi(X_\tau)
    -\int_\tau^{s\wedge\zeta}\mathcal L^{\nu_u}\varphi(u,X_u)\,du,
    \qquad \tau\le s\le T,
\]
is a martingale by optional sampling and the tower property.
Thus the law admits a weak SDE representation up to \(\zeta\). The conditional expected entropy cost on \([\tau,\zeta]\) is finite almost surely, since the expected entropy cost on \([t,\zeta]\) is finite.
Hence the continuation is admissible from \((\tau,X_\tau)\), and its payoff is at most \(V(\tau,X_\tau)\le\overline V(\tau,X_\tau)\). We have
\[
 J(t,x;\nu)\le \mathbb E^\nu_{t,x}\!\left[
    \int_t^\tau(f^{\nu_s}-k(\nu_s))\,ds+\overline V(\tau,X_\tau)\right].
\]
Taking the supremum over the initial laws $\nu$, we obtain
\[
 V(t,x)\le\sup_\nu\mathbb E^\nu_{t,x}\!\left[
   \int_t^\tau(f^{\nu_s}-k(\nu_s))\,ds+\overline V(\tau,X_\tau)\right].
\]
\medskip
\noindent\textit{The subsolution inequality.}
Let $\phi\in C^{1,2}$ touch $\overline V$ from above at $z_0=(t_0,x_0)\in Q$.
Suppose that, for some $\delta>0$,
\[
 [\partial_t\phi+H(t,x,D\phi,D^2\phi)](z_0)<-2\delta.
\]
We first choose $\Delta,r>0$ so that the closed cylinder
$Q_0=[t_0-\Delta,t_0+\Delta]\times\overline B_r(x_0)$ lies in the test
neighborhood of $z_0$ in $Q$, with $\overline V\le\phi$ on $Q_0$.
By continuity, we then shrink $\Delta$ and $r$ so that
\[
 \partial_t\phi+H(t,x,D\phi,D^2\phi)\le-\delta
     \qquad\text{on }Q_0.
\]
Take $Q'=\operatorname{int}Q_0$ in the argument above, and let $\tau$
be the corresponding exit time. Since $\overline V\le\phi$ on $Q_0$,
we can apply It\^o's formula on $\phi$ such that, for $(t,x)\in Q'$,
\[
\begin{aligned}
 V(t,x)-\phi(t,x)
 &\le \sup_\nu\mathbb E^\nu_{t,x}
   \int_t^\tau\bigl[(\partial_t+\mathcal L^{\nu_s})\phi
                      +f^{\nu_s}-k(\nu_s)\bigr](s,X_s)\,ds\\
 &\le -\delta\inf_\nu\mathbb E^\nu_{t,x}[\tau-t],
\end{aligned}
\]
where the last step follows from the inequality of $H$ on $Q_0$.

For $|t-t_0|\le\Delta/2$, $|x-x_0|\le r/2$ and $0<s<\Delta/2$,
the event $\{\tau-t<s\}$ implies $|X_\tau-x|\ge r/2$. By Markov's
inequality, the coefficient bounds and the $L^2$ maximal inequality,
\[
\begin{aligned}
 \sup_\nu\mathbb P^\nu_{t,x}(\tau-t<s)
 \le \frac4{r^2}\sup_\nu\mathbb E^\nu_{t,x}\left[
    \sup_{0\le u\le s}|X_{(t+u)\wedge\tau}-x|^2\right]
 \le \frac{4C(s+s^2)}{r^2}.
\end{aligned}
\]
Choose $s_0\in(0,\Delta/2)$ so that the last upper bound is at most $1/2$.
Then $\inf_\nu\mathbb E^\nu_{t,x}[\tau-t]\ge s_0/2$ for all such starts by Markov's inequality.
Finally, take $(t_i,x_i)\to z_0$ with $V(t_i,x_i)\to\overline V(z_0)$ as $i \to \infty$.
For large $i$, $V(t_i,x_i)-\phi(t_i,x_i)\le-\delta s_0/2$,
contradicting $\overline V(z_0)=\phi(z_0)$.

\medskip
\noindent\textit{Comparison and identification.}
To verify the condition for comparison principle, fix \(t\in(0,T)\), \(x,y\in\Omega\), and \(\eps>0\). Take \(p=(x-y)/\eps\) and let \(M,N\) satisfy
\[
 \begin{pmatrix}M&0\\0&-N\end{pmatrix}
 \le\frac{3}{\eps}\begin{pmatrix}I&-I\\-I&I\end{pmatrix}.
\]
Since $A^a=\sigma\sigma^\top/2$, we have
\[
 \tr(A^a(t,x)M)-\tr(A^a(t,y)N)
 \le \frac{3}{2\eps}\|\sigma(t,x,a)-\sigma(t,y,a)\|^2.
\]
By (H1), we can derive that the diffusion bound is at most $C|x-y|^2/\eps$ and the drift difference satisfies
$(b(t,x,a)-b(t,y,a))\cdot p\le K|x-y|^2/\eps$.
Let $\omega_f$ be the modulus of continuity of $f$ in $x$,
uniform in $t,a$ such that
\[
 \omega_f(r)=\sup_{t,a,\,|x-y|\le r}|f(t,x,a)-f(t,y,a)|.
\]
In particular, $\omega_f(r)\le Kr^\alpha$ by (H1).
For each action law with finite relative entropy, we have
\begin{align*}
 \phantom{\le}\;&H(t,x,p,M)-H(t,y,p,N)\\
 \le\;&\sup_{a\in\mathsf A}\big\{\tr(A^a(t,x)M-A^a(t,y)N)
             +(b(t,x,a)-b(t,y,a))\cdot p+f(t,x,a)-f(t,y,a)\big\}\\
 \le\;&C|x-y|^2/\eps+\omega_f(|x-y|).
\end{align*}
Up to a change of variable arguement, this corresponds to the structural condition (3.14) in the comparison argument of \cite[Theorem~8.2]{cil}. If $\Omega$ is bounded, this argument applies with the given parabolic boundary order.

If $\Omega$ is unbounded, use the spatial localization function
$B(t,x)=e^{c(T-t)}(1+|x|^2)$, with $c$ large enough such that
\[
 \partial_t B+\mathcal L^a B\le0
 \qquad \forall \, a \in \mathsf A.
\]
The existence of such a $c$ follows from the boundedness of $b$ and $A^a$.
For any $\delta>0$, adding $\delta B$ to $\underline w$ preserves
the supersolution inequality, since the increase in $H$ is at most
$\delta\sup_a\mathcal L^a B$. Choose $R$ large enough that
$\delta(1+R^2)\ge\sup_Q(\overline V-\underline w)$. Then
\[
 \overline V\le\underline w+\delta B
     \qquad\text{on }(0,T)\times(\Omega\cap\partial B_R(0)).
\]
The original boundary order is preserved since $B \ge 0$. 
By the comparison principle, we have $\overline V\le\underline w+\delta B$ in $Q\cap((0,T)\times B_R(0))$. Finally, taking $R\to\infty$ and $\delta\downarrow0$, we obtain $\overline V\le\underline w$ in $Q$ for unbounded $\Omega$.

Thus $\overline V\le\underline w$ in $Q$. The inequality
$\underline w\le V$, together with $V\le \overline V$, yields
$\overline V=\underline w=V$. Therefore, we can conclude that $V$ is a continuous viscosity
solution of the HJB equation. The boundary inequalities now give
\[
 \lim_{\substack{(t,x)\to(t_0,x_0)\\(t,x)\in Q}} V(t,x)=h(t_0,x_0)
 \qquad\forall\,(t_0,x_0)\in\Sigma_Q.
\]
If $V_1,V_2$ are two bounded continuous viscosity solutions satisfiying the same terminal condition, then we apply the comparison principle in both directions yields $V_1\le V_2\le V_1$.
This proves uniqueness.
\end{proof}

\paragraph[Proof of Theorem \ref{thm:main}(ii).]{Proof of Theorem~\ref{thm:main}(ii).}\label{sec:value-convergence}
In the proof of (i), it is shown that the iterates $u_n$ are bounded and nondecreasing and satisfy the
Gibbs update and evaluation equation of Proposition~\ref{prop:local}.
Applying the proposition, we obtain
\[
 \underline u:=\sup_n u_n,\qquad
 -\partial_t\underline u-
 H(t,x,D_x\underline u,D_x^2\underline u)\ge0
 \quad\text{in the viscosity sense}.
\]
We then use Remark~\ref{rem:terminal-inequalities} with
$V=U$, $\underline w=\underline u$, and $w_0=u_0$.
It follows from Lemma~\ref{lem:identify} on the extended time interval that we have
$\overline{U}=\underline u=U$ and continuity.
By Dini's theorem,
\[
 \sup_{(t,x)\in K}|u_n(t,x)-U(t,x)|\longrightarrow0
 ,\quad\text{as }n\to\infty\qquad\bigl(K\subset[0,T]\times\R^d\text{ compact}\bigr).
\]

\subsection{Classical regularity and verification}\label{sec:basic-verification}

\paragraph{Proof of Theorem~\ref{thm:main}(iii).}
It remains to show that the viscosity solution \(U\) from part (ii) is classical in the interior.
We first use Krylov's \(W^{1,2}_q\) theory to obtain local H\"older continuity of \(D_xU\).
We then use this regularity to control the oscillation of \(H(z,D_xU(z),M)\) and apply Wang's regularity theorem~\cite[Theorem~1.1]{wang} to derive the H\"older continuity of \(D_x^2U\).

Fix \(q>d+2\). To apply Krylov's Theorem 1.9 and Lemma 3.4~\cite{krylov-parabolic-sobolev}, set
\[
 F(z,M)=H(z,0,M)-H(z,0,0).
\]
Write $z=(t,x)$ and $z'=(t',x')$.
For a matrix $P\ge0$, (H2) implies
$\kappa\tr P\le\tr(A^\nu(z)P)\le K_A\tr P$ uniformly in $\nu$. Then we have
\[
 \kappa\tr P\le H(z,p,M+P)-H(z,p,M)\le K_A\tr P.
\]
Since $H$ is a supremum of affine functions of $M$, \(F\) is convex and uniformly elliptic, with \(F(z,0)=0\). By (H1),
$|b^\nu(z)\cdot(p-p')|\le K_b|p-p'|$ uniformly in $\nu$, so
we have
\begin{equation}\label{eq:hamiltonian-gradient-bound}
 |H(z,p,M)-H(z,p',M)|\le K_b|p-p'|.
\end{equation}
As \(|H(z,0,0)|\le\|f\|_\infty\), it follows from~\eqref{eq:hamiltonian-gradient-bound} that
\[
 |H(z,p,M)-F(z,M)|\le K_b|p|+\|f\|_\infty.
\]
This verifies Krylov's Assumption 1.2 without a term proportional to \(|M|\).

For the oscillation condition in Krylov's Assumption 1.3, By (H1) and $A^a=\tfrac12\sigma\sigma^\top$, we have
\[
 |A^a(z)-A^a(z')|
 \le \tfrac12\bigl(|\sigma(z,a)|+|\sigma(z',a)|\bigr)
                 |\sigma(z,a)-\sigma(z',a)|
 \le C\rho(z,z')^\alpha.
\]
For each \(\nu\) with \(k(\nu)<\infty\). By (H1) and the bound on $A^a$, we have
\begin{align*}
 &\big|(b^\nu(z)-b^\nu(z'))\cdot p
      +\tr((A^\nu(z)-A^\nu(z'))M)+f^\nu(z)-f^\nu(z')\big|\\
 &\qquad\le C\rho(z,z')^\alpha(1+|p|+|M|).
\end{align*}
Taking suprema in both directions, we obtain
\begin{equation}\label{eq:hamiltonian-holder-bound}
 |H(z,p,M)-H(z',p,M)|
 \le C\rho(z,z')^\alpha(1+|p|+|M|).
\end{equation}

By the H\"older bound \eqref{eq:hamiltonian-holder-bound} on $H$ at
$(p,M)=(0,M)$ and $(0,0)$,
\[
 |F(z,M)-F(z',M)|\le C\rho(z,z')^\alpha(2+|M|).
\]
Let $z_0=(t_0,x_0)$ and $Q_r=(t_0,t_0+r^2)\times B_r(x_0)$ with
$\overline Q_r\subset(0,T)\times\R^d$.
Choose \(R_0\in(0,1]\) with \(t_0+r^2+R_0^2<T\).
For \(z_c=(t_c,x_c)\in Q_r\) and \(0<h\le R_0\), we have
\[
 \sup_{\substack{z\in(t_c,t_c+h^2)\times(B_h(x_c)\cap B_r(x_0))\\ |M|\ge1}}
 \frac{|F(z,M)-F(z_c,M)|}{|M|}\le Ch^\alpha.
\]
Taking \(R_0\) smaller if needed, this estimate verifies Krylov's Assumption 1.3.

The parabolic boundary for the backward equation is
\[
 \partial_p Q_r=
 ([t_0,t_0+r^2]\times\partial B_r(x_0))
 \cup (\{t_0+r^2\}\times\overline B_r(x_0)).
\]
Choose smooth $g_j$ on $\overline Q_r$ with
$\varepsilon_j=\sup_{\partial_p Q_r}|g_j-U|\to0$ as
$j\to\infty$. By \cite[Theorem~1.9]{krylov-parabolic-sobolev}, there exist
$v_j\in W^{1,2}_q(Q_r)\cap C(\overline Q_r)$ satisfying
\[
 \partial_t v_j+H(z,D_xv_j,D_x^2v_j)=0
 \quad\text{a.e.\ in }Q_r,\qquad v_j=g_j\quad\text{on }\partial_p Q_r.
\]
To compare \(v_j\) with \(U\), reverse time by setting \(s=T-t\) and \(\widetilde v_j(s,x)=v_j(T-s,x)\). Then
\[
 \partial_s\widetilde v_j+
 [H(T-s,x,0,0)-H(T-s,x,D_x\widetilde v_j,D_x^2\widetilde v_j)]
 =H(T-s,x,0,0).
\]
The operator \((p,M)\mapsto H(T-s,x,0,0)-H(T-s,x,p,M)\) vanishes at \((0,0)\), is uniformly elliptic,
and is Lipschitz in \(p\) by \eqref{eq:hamiltonian-gradient-bound}.
By Koike and \'{S}wi\k{e}ch~\cite[Proposition~4.1]{koike-swiech}, \(v_j\) is a viscosity solution.
Comparison with
$U\pm\varepsilon_j$ gives
\[
 \|v_j-U\|_{L^\infty(Q_r)}\le\varepsilon_j .
\]

For every cylinder $Q'$ whose closure is a compact subset of $Q_r$,
\cite[Lemma~3.4, (3.5)]{krylov-parabolic-sobolev} gives
\[
 \|D_x^2v_j\|_{L^q(Q')}\le C_{Q',Q_r,q}(1+\|v_j\|_{L^\infty(Q_r)}).
\]
Interpolation on interior cylinders bounds $D_xv_j$ in $L^q$
in terms of $v_j$ and $D_x^2v_j$. The HJB equation for $v_j$ then
bounds $\partial_t v_j$ in $L^q$, since $H$ grows at most
linearly in $(p,M)$. Thus
\[
 \|v_j\|_{W^{1,2}_q(Q')}\le C_{Q',Q_r,q}(1+\|v_j\|_{L^\infty(Q_r)}).
\]
By comparison, $\|v_j\|_{L^\infty(Q_r)}\le
\|U\|_{L^\infty(Q_r)}+\varepsilon_j$ and $\varepsilon_j\to0$, so the right-hand side
is bounded uniformly in $j$. It follows from weak compactness and uniform convergence that $U\in W^{1,2}_q(Q')$. By the
parabolic Sobolev--Morrey embedding, we have
\[
 D_xU\in C_{\rm loc}^{\gamma/2,\gamma}((0,T)\times\R^d),
 \qquad 0<\gamma<1-\frac{d+2}{q}.
\]

Since \(D_xU\) is locally H\"older continuous, if $U-\phi$ has a local extremum at $z$, then
$D_x\phi(z)=D_xU(z)$. We can conclude that $U$ solves the viscosity equation
with the convex, uniformly elliptic operator
$M\mapsto H(z,D_xU(z),M)$.
To check Wang's oscillation condition, we apply
\eqref{eq:hamiltonian-gradient-bound} and \eqref{eq:hamiltonian-holder-bound}
on a closed cylinder lying in the interior. As \(D_xU\) is bounded and \(\gamma\)-H\"older continuous, we have
\begin{align}
 \phantom{\le}\;&|H(z,D_xU(z),M)
       -H(z',D_xU(z'),M)|\notag\\
 \le\;&K_b|D_xU(z)-D_xU(z')|
       +C\rho(z,z')^\alpha\bigl(1+|D_xU(z')|+|M|\bigr)\notag\\
 \le\;&C\rho(z,z')^{\alpha_1}(1+|M|),\qquad \alpha_1=\min\{\alpha,\gamma\}.
 \label{eq:value-hamiltonian-oscillation}
\end{align}
By \eqref{eq:value-hamiltonian-oscillation}, one can check that the oscillation condition in Wang's Theorem 1.1 is satisfied.
For the uniform estimate on the frozen equations, fix an interior point \(z_0\). For each symmetric \(N\), the operator
\[
 M\longmapsto H(z_0,D_xU(z_0),N+M)-H(z_0,D_xU(z_0),N)
\]
is convex and uniformly elliptic with constants independent of \(N\).
Thus Wang's Theorem 4.13~\cite{wang} applies uniformly to the frozen equations.
Applying \cite[Theorem~1.1]{wang} to the forward equation gives the local
$C^{1+\eta_0/2,\,2+\eta_0}$ regularity of $U$ for some $0<\eta_0\le\alpha$.
We can conclude that \(U\) is a classical solution in the interior.

We now bootstrap the H\"older exponent from \(\eta_0\) to \(\alpha\), where the improvement at each step is from \(\eta\) to \(\min\{\alpha,2\eta\}\).
Suppose that \(U\) has local \(C^{1+\eta/2,\,2+\eta}\) regularity for some \(0<\eta\le\alpha\).
For a symmetric matrix $B$, differentiating \eqref{eq:H} in the direction $B$, with $G=G(z,p,M)$, gives
\begin{align*}
 D_M H(z,p,M)[B]
 &=\int_{\mathsf A}\tr(A^a(z)B)\,G(da),\\
 D_M^2 H(z,p,M)[B,B]
 &=\frac{1}{\lambda}\left[
   \int_{\mathsf A}\bigl(\tr(A^a(z)B)\bigr)^2\,G(da)
   -\left(\int_{\mathsf A}\tr(A^a(z)B)\,G(da)\right)^2
   \right]\le \frac{C}{\lambda}|B|^2 .
\end{align*}
The bracketed term is the variance of $\tr(A^a(z)B)$ under $G$.

Fix $z_0=(t_0,x_0)$. For $z=(t,x)$, set
\[
 (p,M)=(D_xU(z),D_x^2U(z)),\qquad
 (p_0,M_0)=(D_xU(z_0),D_x^2U(z_0)).
\]
Let $P_0$ be the degree-two parabolic Taylor polynomial of \(U\) at $z_0$.
Define
\[
 A_0=\int_{\mathsf A} A^a(z_0)\,G(z_0,p_0,M_0)(da),
 \qquad \kappa I\le A_0\le K_A I\quad\text{by (H2)}.
\]

Consider the cylinder
$Q_r(z_0)=(t_0,t_0+r^2)\times B_r(x_0)$ with $r\le1$, we have
\begin{align*}
 |p-p_0|&\le C\bigl(|x-x_0|+|t-t_0|^{(1+\eta)/2}\bigr)\le Cr,\\
 |M-M_0|&\le C\rho(z,z_0)^\eta\le Cr^\eta .
\end{align*}
Since $\partial_tP_0=\partial_tU(z_0)$ and $D_x^2P_0=M_0$, the HJB
equation gives
\[
\begin{gathered}
 \partial_t(U-P_0)+\tr(A_0D_x^2(U-P_0))
 =\big[H(z_0,p,M)-H(z,p,M)\big]\\
 \quad+\big[H(z_0,p_0,M)-H(z_0,p,M)\big]
 +\big[H(z_0,p_0,M_0)-H(z_0,p_0,M)
             +\tr\big(A_0(M-M_0)\big)\big].
\end{gathered}
\]
Based on (H1), the local boundedness
of the derivatives, the Lipschitz bound in $p$, and Taylor's formula
in $M$ with the variance bound above,
we can derive that the three bracketed terms are bounded
in absolute value by $Cr^\alpha$, $Cr$, and $C_\lambda r^{2\eta}$,
respectively. Therefore
\[
 \big|\partial_t(U-P_0)+\tr(A_0D_x^2(U-P_0))\big|
 \le C_\lambda(r^\alpha+r^{2\eta}).
\]
Set \(\eta_1=\min\{\alpha,2\eta\}\). For $q>1+d/2$,
\[
  \big\|\partial_t(U-P_0)+\tr(A_0D_x^2(U-P_0))\big\|_{L^q(Q_r(z_0))}
      \le C_\lambda r^{\eta_1}|Q_r(z_0)|^{1/q}
      \le C_\lambda r^{\eta_1+(d+2)/q}.
\]
By \cite[Corollary~1.4]{han-parabolic}, applied to $U-P_0$ in forward
time, there exists a single parabolic polynomial $P$ of degree at most two
such that
\[
  \sup_{Q_r(z_0)}|U-P_0-P|\le C_\lambda r^{2+\eta_1}
  \qquad\text{for all sufficiently small }r.
\]
Since $U-P_0$ is already $O(r^{2+\eta})$, $P=o(r^2)$ on $Q_r(z_0)$ as $r\downarrow0$, so $P=0$. We can show that, uniformly over centers on each interior compact set,
\[
  \sup_{Q_r(z_0)}|U-P_0|\le C_\lambda r^{2+\eta_1}.
\]

For two centers $z_0,z_1$ at a sufficiently small parabolic distance $r$,
let $P_1$ be the Taylor polynomial at $z_1$. The intersection of the
cylinders of radius $2r$ contains a cylinder of radius $r$.
On the common cylinder, both \(P_0\) and \(P_1\) approximate \(U\) with error \(O(r^{2+\eta_1})\). Taking spatial
second differences and a first time difference of $P_0-P_1$ in this
common cylinder, it follows that
\[
 |D_x^2U(z_0)-D_x^2U(z_1)|+|\partial_tU(z_0)-\partial_tU(z_1)|
 \le Cr^{-2}\sup_{Q_{2r}(z_0)\cap Q_{2r}(z_1)}|P_0-P_1|
 \le C_\lambda r^{\eta_1} .
\]
This gives local $C^{1+\eta_1/2,\,2+\eta_1}$ regularity. Iterating
$\eta\mapsto\min\{\alpha,2\eta\}$ from $\eta_0$ proves the
asserted local regularity on $[0,T)$.

\paragraph{(iv)}\label{par:verify}
Let us apply Lemma~\ref{lem:gibbs-reg} to $w=U$, using the regularity
from (iii). It follows that the feedback $\pi^*$ has a unique weak state law up to
$T$. By (H1), $b^{\pi^*},A^{\pi^*},f^{\pi^*}$ are bounded.
Using the formula of Gibbs law in \eqref{eq:G} and the
classical equation in \eqref{eq:HJB}, we have
\begin{align*}
 H(z,D_xU,D_x^2U)
 &=\cL^{\pi^*}U+f^{\pi^*}-k(\pi^*),\\
 (\partial_t+\cL^{\pi^*})U+f^{\pi^*}&=k(\pi^*).
\end{align*}
Take $w=U$,
$\pi=\pi^*$, $\zeta=T$ and $R=0$ in  \eqref{eq:stopped-budget-shared}, it follows that
\[
 \E^{\pi^*}_{t,x}\!\int_t^T k(\pi^*)(s,X_s)\,ds
 =\E^{\pi^*}_{t,x}\!\left[g(X_T)+\int_t^T f^{\pi^*}(s,X_s)\,ds\right]
     -U(t,x)<\infty,
\]
since
$U(T,X_T)=g(X_T)$.
Hence $\pi^*$ is admissible, and rearranging the identity yields
\[
 U(t,x)
  =\E^{\pi^*}_{t,x}\!\left[g(X_T)+
            \int_t^T(f^{\pi^*}-k(\pi^*))(s,X_s)\,ds\right]
  =J(t,x;\pi^*).
\]

\subsection{Convergence of the Gibbs feedbacks}\label{sec:basic-feedback}

\paragraph{Proof of Theorem~\ref{thm:main}(v).}
By \eqref{eq:identity} and \eqref{eq:eval},
\begin{equation}
 (\partial_t+\cL^{\pi_n})(U-u_n)
 =-\lambda\KL(\pi_n\Vert\pi^*),\qquad U-u_n\ge0.
 \label{eq:gap-pde}
\end{equation}
Fix a compact $K\subset(0,T)\times\R^d$. On a finite cover of $K$ as in
\eqref{eq:measure}, we use the Krylov estimate \eqref{eq:krylov} to yield
\begin{equation}
 \int_K \bigl(\lambda\KL(\pi_n\Vert\pi^*)\bigr)^\gamma
 \le \sum_{i=1}^{J} C_i (U-u_n)(z_i)^\gamma
 \longrightarrow0,\qquad\text{as }n\to\infty.
 \label{eq:kl-local}
\end{equation}
The constants are independent of $n$, and the limit
follows from (ii). By Pinsker's inequality,
$\|\pi_n-\pi^*\|_{\TV}^2\le \KL(\pi_n\Vert\pi^*)/2$, so the TV distance
tends to zero in measure on $K$. Since the distance is bounded by one
and $K$ has finite measure, it converges to zero in $L^p(K)$ for every
$1\le p<\infty$.\hfill\qedsymbol

\section{Proofs of Policy Iteration Convergence with State Absorption}\label{sec:abs-proofs}

\subsection{Estimates at the first hit and boundary continuity}\label{sec:barrier}

We first bound the time and displacement up to the first hit,which is uniformly over controls.

\begin{lemma}%[Uniform estimates up to the first hit]
\label{lem:first-hit}
Under Assumption (A), there is a constant $C_T$ independent of the
initial point $(t,z)$ and the interior control $\nu^+$ such that, for $z=(x,r)\in D$,
\begin{align}
 \E_{t,z}^{\nu^+}(\theta-t)&\le C_T r\wedge(T-t),\label{eq:hit}\\
 \E_{t,z}^{\nu^+}\!\left[\sup_{t\le s\le\theta}|Z_s-z|^2\right]
    &\le C_T\E_{t,z}^{\nu^+}(\theta-t).\label{eq:disp}
\end{align}
\end{lemma}

\begin{proof}[Proof of Lemma~\ref{lem:first-hit}]
We start from a fixed admissible interior law with control $\nu$. Set $\bar b=\sup_{t,z,a}|b_+(t,z,a)|$
and take $c>0$ such that $c\kappa_+>\bar b$. One can choose a constant $C_0$ such that
$C_0 c e^{-c}(c\kappa_+-\bar b)\ge1$. On the set
$\{(x,r)\in D:0<r<1\}$, the function $v(r)=C_0(1-e^{-cr})$ satisfies
\[
 \mathcal L_+^a v(r)=C_0c e^{-cr}\bigl(b_+^{a,r}-cA_+^{a,rr}\bigr)\le-1
 \qquad(a\in\mathsf A_+).
\]
Here we denote $b_+^{a,r}$ as the $R$ component of the drift and $A_+^{a,rr}$
as the corresponding diagonal entry of $A_+^a$. 

For $0<r<1$, let $\zeta=\theta\wedge\inf\{s\ge t:R_s=1\}$.
By continuity of $R$, we have 
$0<R_s<1$ over $t\le s<\zeta$. Applying It\^o's formula yields
\[
 \E[v(R_\zeta)]
 =v(r)+\E\!\int_t^\zeta\mathcal L_+^{\nu_s}v(s,Z_s)\,ds
 \le v(r)-\E(\zeta-t).
\]
As $R_\zeta\in[0,1]$, we have $v(R_\zeta)\ge0$, and
$v(R_\zeta)=v(1)$ on $\{R_\zeta=1\}$. Consequently,
\begin{equation}\label{eq:strip}
 \E(\zeta-t)+v(1)\Pp(R_\zeta=1)
 \le \E(\zeta-t)+\E[v(R_\zeta)]\le v(r).
\end{equation}
On $\{\zeta<\theta\}$, the process hits $1$ at $\zeta$,
and $\theta-\zeta\le T-t$. Therefore
\[
 \E(\theta-t)
 \le \E(\zeta-t)+(T-t)\Pp(R_\zeta=1)
 \le v(r)\left(1+\frac{T-t}{v(1)}\right)\le C_T r.
\]
The last inequality above follows from $v(1)>0$ and 
$
 v(r)=C_0\int_0^r c e^{-cs}\,ds\le C_0cr.
$

For $r\ge1$, we have $\theta-t\le T-t\le Tr$.

To bound the displacement, write out the dynamic as the sum of
the drift and martingale integrals. Then the drift satisfies
\[
 \sup_{t\le s\le\theta}
   \left|\int_t^s b_+^{\nu_u}(u,Z_u)\,du\right|^2
 \le \bar b^2(\theta-t)^2.
\]
With
$\sigma_s=(2A_+^{\nu_s}(s,Z_s))^{1/2}$ for $s<\theta$, for the martingale term, we have
\begin{align*}
 \E\sup_{t\le s\le\theta}
   \left|\int_t^s \sigma_u\,dW_u\right|^2
 &=\E\sup_{t\le s\le T}
   \left|\int_t^{s\wedge\theta}\sigma_u\,dW_u\right|^2\\
 &\le 4\E\left|\int_t^\theta\sigma_u\,dW_u\right|^2\\
 &=4\E\int_t^\theta|\sigma_u|^2\,du
  \le C\E(\theta-t).
\end{align*}
The inequalities use Doob's $L^2$ inequality and It\^o's isometry. It follows that
\[
 \E\!\left[\sup_{t\le s\le\theta}|Z_s-z|^2\right]
 \le C\E\big[(\theta-t)^2+(\theta-t)\big]
 \le C(1+T)\E(\theta-t),
\]
since $0\le\theta-t\le T$.
\end{proof}

Denote the parabolic boundary of $[0,T)\times D$ as
\[
 \Sigma=([0,T]\times\Gamma)\cup(\{T\}\times\overline D).
\]
We now show that the stopped payoff coverges in $L^1$ to the boundary value as the initial point approaches either the lateral boundary or the terminal boundary, uniformly over interior controls.

\begin{lemma}%[Continuity of the stopped payoff at the parabolic boundary]
\label{lem:payoff-data}
Under Assumption (A), let $\Psi$ be bounded and continuous on $[0,T]\times\mathbb R^d$,
with $\Psi(T,x)=g_\partial(x)$. Define $h$ on $\Sigma$ by
\[
 h(s,(x,0))=\Psi(s,x),\qquad h(T,z)=g_+(z).
\]
Then, for every $(t_0,z_0)\in\Sigma$, the following limits hold as
$(t,z)\to(t_0,z_0)$ from $[0,T)\times D$:
\begin{equation}\label{eq:payoff-data}
 \sup_{\nu^+}\E^{\nu^+}_{t,z}
     |G_\Psi(\theta,Z_\theta)-h(t_0,z_0)|\longrightarrow0,
 \qquad
 \sup_{\nu^+}\E^{\nu^+}_{t,z}(\theta-t)\longrightarrow0 .
\end{equation}
\end{lemma}

\begin{proof}[Proof of Lemma~\ref{lem:payoff-data}]

At the intersection of the two parts of $\Sigma$,
\begin{equation*}
 \Psi(T,x)=g_\partial(x)=g_+(x,0).
\end{equation*}
Hence $h\in C_b(\Sigma)$ and $G_\Psi(\theta,Z_\theta)=h(\theta,Z_\theta)$,
including on $\{\tau=T\}$.

Fix $(t_0,z_0)\in\Sigma$ and let $(t,z)\in[0,T)\times D$, with $z=(x,r)$.
By Lemma~\ref{lem:first-hit}, as $(t,z)\to(t_0,z_0)$, both right-hand sides below tend to zero:
\[
\begin{aligned}
 &\sup_{\nu^+}\E_{t,z}^{\nu^+}(\theta-t)\le C_T r\wedge(T-t),\\
 &\sup_{\nu^+}\E_{t,z}^{\nu^+}|Z_\theta-z|^2
 \le C_T\sup_{\nu^+}\E_{t,z}^{\nu^+}(\theta-t).
\end{aligned}
\]
By the triangle inequality and Cauchy--Schwarz,
\begin{align*}
 \sup_{\nu^+}\E_{t,z}^{\nu^+}\bigl[|\theta-t_0|+|Z_\theta-z_0|\bigr]
 &\le |t-t_0|+|z-z_0|+\sup_{\nu^+}\E_{t,z}^{\nu^+}(\theta-t)\\
 &\quad+\left(\sup_{\nu^+}\E_{t,z}^{\nu^+}|Z_\theta-z|^2\right)^{1/2}
 \longrightarrow0
 \qquad\text{as }(t,z)\to(t_0,z_0).
\end{align*}
For $\delta>0$, let $B_\delta=\{|\theta-t_0|+|Z_\theta-z_0|<\delta\}$.
By Markov's inequality,
\begin{align*}
 \sup_{\nu^+}\Pp_{t,z}^{\nu^+}(B_\delta^c)
 &\le \frac{1}{\delta}\sup_{\nu^+}\E_{t,z}^{\nu^+}
          \bigl[|\theta-t_0|+|Z_\theta-z_0|\bigr]
 \longrightarrow0
 \qquad\text{as }(t,z)\to(t_0,z_0).
\end{align*}

Given $\varepsilon>0$, choose $\delta>0$ so that
$|h(s,y)-h(t_0,z_0)|\le\varepsilon$ for $(s,y)\in\Sigma$ with
$|s-t_0|+|y-z_0|<\delta$. Since $(\theta,Z_\theta)\in\Sigma$, the payoff
difference is at most $\varepsilon$ on $B_\delta$ and at most
$2\|h\|_\infty$ on $B_\delta^c$. Therefore, for each $\nu^+$, we have
\[
 \E_{t,z}^{\nu^+}|G_\Psi(\theta,Z_\theta)-h(t_0,z_0)|
 \le \varepsilon\,\Pp_{t,z}^{\nu^+}(B_\delta)
      +2\|h\|_\infty\,\Pp_{t,z}^{\nu^+}(B_\delta^c)
 \le \varepsilon+2\|h\|_\infty\,\Pp_{t,z}^{\nu^+}(B_\delta^c).
\]
If follows from the above probability bound that 
\begin{equation*}
 \limsup_{\substack{(t,z)\to(t_0,z_0)\\(t,z)\in[0,T)\times D}}
 \sup_{\nu^+}\E_{t,z}^{\nu^+}|G_\Psi(\theta,Z_\theta)-h(t_0,z_0)|
 \le\varepsilon .
\end{equation*}
Letting $\varepsilon\downarrow0$ proves the payoff limit.
\end{proof}

\subsection{Evaluation of the boundary and interior policies}\label{sec:proof-abs}

\paragraph{Proof of Theorem~\ref{thm:abs}(i).}
To derive the result at $t=0$, we extend both sets of coefficients to negative times as in the proof of
Theorem~\ref{thm:main}(i).

For the boundary iterates, apply the proof of Theorem~\ref{thm:main}(i)
with $(m,\lambda,g)=(m_\partial,\lambda_\partial,g_\partial)$ and
stopping time $T$. 
It follows that each $\Phi_{\ell_n}$ is the unique bounded continuous solution of its
evaluation equation in \eqref{eq:side}, with the asserted local
regularity.

For later use, the terminal estimates for the boundary process are
\begin{equation}
 \sup_{\nu^\partial}\E^{\nu^\partial}_{t,x}|X_T-x|^2\le C_T(T-t),
 \label{eq:boundary-moment-i}
\end{equation}
and, as $(t,x)\to(T,x_0)$,
\begin{equation}\label{eq:abs-terminal-payoff}
 \sup_{\nu^\partial}\left|\E^{\nu^\partial}_{t,x}[g_\partial(X_T)]-g_\partial(x_0)\right|\to0.
\end{equation}
For $U_n$, we again argue by induction.

Set $U_0=J_+^{\Phi_0}(\cdot;m_+)$.
Let $h$ be the payoff on $\Sigma$ in Lemma~\ref{lem:payoff-data} with
$\Psi=\Phi_0$. As $k_+(m_+)=0$, the lemma implies, as
$(t,z)\to(t_0,z_0)\in\Sigma$ from $[0,T)\times D$,
\begin{equation*}
 |U_0(t,z)-h(t_0,z_0)|
 \le \E^{m_+}_{t,z}|G_{\Phi_0}(\theta,Z_\theta)-h(t_0,z_0)|
       +\|f_+\|_\infty\E^{m_+}_{t,z}(\theta-t)\longrightarrow0 .
\end{equation*}
By (H1) and \eqref{eq:stages}, the coefficients averaged under $m_+$
satisfy the conditions of Lemma~\ref{lem:stopped-eval} with $\gamma=\alpha$.
To apply Lemma~\ref{lem:stopped-eval}, we can extend $h$ to $[0,T]\times\overline D$ by
\begin{equation*}
 \widetilde h(s,(y,r))=\Phi_0(s,y)+g_+(y,r)-g_\partial(y).
\end{equation*}
Since \(g_+(x,0)=g_\partial(x)\) and \(\Phi_0(T,\cdot)=g_\partial\), this bounded continuous function agrees with \(h\) on \(\Sigma\). Therefore, we use Lemma~\ref{lem:stopped-eval} to identify $U_0$ as the unique bounded classical solution of
its evaluation equation, with local $C^{1+\alpha/2,\,2+\alpha}$ regularity.

Suppose $U_n$ is bounded, continuous on $[0,T]\times\overline D$,
and locally $C^{1+\alpha/2,\,2+\alpha}$. Using the evaluation equation in
\eqref{eq:side} and \eqref{eq:identity}, we can derive that 
\begin{equation}
 R_{+,n}=\partial_t U_n+H_+(\cdot,D_zU_n,D_z^2U_n)
        =\lambda_+\KL(\pi_n^+\|\pi_{n+1}^+)\ge0 .
\end{equation}
Using the Gibbs update, we also have
\begin{equation}
 (\partial_t+\mathcal L_+^{\pi_{n+1}^+})U_n+f_+^{\pi_{n+1}^+}
 =k_+(\pi_{n+1}^+)+R_{+,n}.
 \label{eq:old-new}
\end{equation}
Apply Lemma~\ref{lem:gibbs-reg} with $\alpha'=\alpha$, then the new averaged
coefficients and entropy cost are locally in $C^{\alpha/2,\,\alpha}$,
and the stopped law under $\pi_{n+1}^+$ is unique. Applying It\^o formula and \eqref{eq:old-new} yield
\begin{align*}
 0\le \E\!\int_t^\theta k_+(\pi_{n+1}^+)(s,Z_s)\,ds
 &\le \E\!\left[
   G_{\Phi_{\ell_n}}(\theta,Z_\theta)
   +\int_t^\theta f_+^{\pi_{n+1}^+}(s,Z_s)\,ds
 \right]-U_n(t,z)\\
 &\le 2\|U_n\|_\infty+T\|f_+\|_\infty .
\end{align*}
For $(t_0,z_0)\in\Sigma$, Lemma~\ref{lem:payoff-data}
with $\Psi=\Phi_{\ell_n}$ and continuity of $U_n$ give, as
$(t,z)\to(t_0,z_0)$ from $[0,T)\times D$,
\begin{gather*}
 \E[G_{\Phi_{\ell_n}}(\theta,Z_\theta)]-U_n(t,z)\longrightarrow0,\qquad
 \left|\E\!\int_t^\theta f_+^{\pi_{n+1}^+}(s,Z_s)\,ds\right|
 \le\|f_+\|_\infty\E(\theta-t)\longrightarrow0.
\end{gather*}
By \eqref{eq:stopped-budget-shared} in the proof of
Lemma~\ref{lem:stopped-budget},
\begin{equation*}
 \E\!\int_t^\theta k_+(\pi_{n+1}^+)(s,Z_s)\,ds\longrightarrow0
 \qquad\text{as }(t,z)\to(t_0,z_0)\text{ from }[0,T)\times D.
\end{equation*}

Define $U_{n+1}$ by
\begin{equation*}
 U_{n+1}(t,z):=\E_{t,z}^{\pi_{n+1}^+}\!\left[
 G_{\Phi_{\ell_{n+1}}}(\theta,Z_\theta)
 +\int_t^\theta(f_+^{\pi_{n+1}^+}-k_+(\pi_{n+1}^+))(s,Z_s)\,ds
 \right].
\end{equation*}
By Lemma~\ref{lem:payoff-data} with $\Psi=\Phi_{\ell_{n+1}}$, we have, for approaches from $[0,T)\times D$,
\begin{gather*}
 U_{n+1}(t,z)\to\Phi_{\ell_{n+1}}(t_0,x_0)
 \qquad\text{as }(t,z)\to(t_0,(x_0,0)),\quad t_0<T,\\
 U_{n+1}(t,z)\to g_+(z_0)
 \qquad\text{as }(t,z)\to(T,z_0),\quad z_0\in\overline D .
\end{gather*}
Apply Lemma~\ref{lem:stopped-eval} with $\gamma=\alpha$ and the extension
\begin{equation*}
 \widetilde h(s,(y,r))=\Phi_{\ell_{n+1}}(s,y)+g_+(y,r)-g_\partial(y).
\end{equation*}
This proves existence, uniqueness and local $C^{1+\alpha/2,\,2+\alpha}$
regularity for the interior evaluation at step $n+1$.

\subsection{Value convergence and classical regularity}\label{sec:abs-limits}

\paragraph{Proof of Theorem~\ref{thm:abs}(ii) and identification in (iii).}
We first apply the proof of Theorem~\ref{thm:main}(ii) to the boundary problem on \(\R^d\).
For Lemma~\ref{lem:identify}, the terminal payoff estimate \eqref{eq:abs-terminal-payoff} gives the terminal upper bound for \(\Phi^*\), and \(\Phi_0\) gives the terminal lower bound for the limit of the boundary iterates.
Hence \((\Phi_{\ell_n})\) is nondecreasing and converges to \(\Phi^*\) if \(\ell_n\to\infty\).

For the interior iteration, the stopped payoff identity \eqref{eq:stopped-gain-shared} yields
\begin{align}
 U_{n+1}(t,z)-U_n(t,z)
 &=\E^{\pi_{n+1}^{+}}_{t,z}\!\left[\int_t^\theta R_{+,n}(s,Z_s)\,ds
       +\ind_{\{\tau<T\}}(\Phi_{\ell_{n+1}}-\Phi_{\ell_n})(\tau,X_\tau)\right].
 \label{eq:gain}
\end{align}
The first term is nonnegative since \(R_{+,n}\ge0\), and the second by monotonicity of \(\Phi_{\ell_n}\).
Thus
\[
 -C\le U_0\le U_n=J_+^{\Phi_{\ell_n}}(\,\cdot\,;\pi_n^+)
 \le J_+^{\Phi^*}(\,\cdot\,;\pi_n^+)\le U^{\rm abs}\le C .
\]

Write \(\underline U=\sup_n U_n\). By the Gibbs update~\eqref{eq:synch}, the policy evaluation equation \eqref{eq:side}, and Proposition~\ref{prop:local},
\(\underline U\) is a viscosity supersolution of the interior HJB equation.
Suppose first that \(\ell_n\to\infty\). To prove \(\underline U=U^{\rm abs}\), it remains to check the boundary inequalities in Lemma~\ref{lem:identify}:
\[
 \limsup_{(t,z)\to(t_0,z_0)} U^{\rm abs}(t,z)
 \le h(t_0,z_0)
 \le \liminf_{(t,z)\to(t_0,z_0)} \underline U(t,z),
 \qquad (t_0,z_0)\in\Sigma.
\]
We take $(t,z)$ from \((0,T)\times D\). Here \(h(t_0,(x_0,0))=\Phi^*(t_0,x_0)\) for \(0<t_0<T\), and \(h(T,z_0)=g_+(z_0)\).
We first prove the right-hand inequality. Fix \((t_0,x_0,0)\) with \(0<t_0<T\). Since \(\underline U\ge U_N\), we have for every \(N\)
\begin{gather}
 \liminf_{\substack{(t,x,r)\to(t_0,x_0,0)\\0<t<T,\ r>0}}\underline U(t,x,r)
     \ge\Phi_{\ell_N}(t_0,x_0).
 \label{eq:lowertrace-fixed}
\end{gather}
Taking the supremum over \(N\), we obtain
\begin{gather}
 \liminf_{\substack{(t,x,r)\to(t_0,x_0,0)\\0<t<T,\ r>0}}\underline U(t,x,r)
     \ge\sup_N\Phi_{\ell_N}(t_0,x_0)=\Phi^*(t_0,x_0).
 \label{eq:lowertrace}
\end{gather}
For each $z_0\in\overline D$, including $z_0\in\Gamma$, the bound
$\underline U\ge U_0$ and continuity of $U_0$ at $T$ give
\[
 \liminf_{\substack{(t,z)\to(T,z_0)\\0<t<T,\ z\in D}}\underline U(t,z)
 \ge g_+(z_0).
\]

For the left-hand inequality, fix \((t_0,z_0)\in\Sigma\). By the payoff formula \eqref{eq:killed} we have
\[
 U^{\rm abs}(t,z)-h(t_0,z_0)
 \le \sup_{\nu^+\in\mathcal U_+(t,z)}\E^{\nu^+}_{t,z}\!\left[
 |G_{\Phi^*}(\theta,Z_\theta)-h(t_0,z_0)|
 +\|f_+\|_\infty(\theta-t)
 \right].
\]
By Lemma~\ref{lem:payoff-data} with \(\Psi=\Phi^*\), the right-hand side tends to zero, so
\(\limsup_{(t,z)\to(t_0,z_0)}U^{\rm abs}(t,z)\le h(t_0,z_0)\).
Lemma~\ref{lem:identify} therefore yields \(U^{\rm abs}=\underline U\), which is the unique bounded continuous viscosity solution of the interior HJB equation with terminal value \(g_+\) and boundary value \(\Phi^*\).
Dini's theorem upgrades the pointwise convergence of $U_n$
to locally uniform convergence on $[0,T]\times\overline D$ as \(n\to\infty\).

\medskip
If $\ell_n$ is bounded, it is eventually constant, say equal to $L$.
The same interior comparison uses \(\Phi_L\) in place of \(\Phi^*\).
Thus \(U_n\) converges to \(\sup_{\nu^+\in\mathcal U_+(t,z)}J_+^{\Phi_L}(t,z;\nu^+)\), locally uniformly as \(n\to\infty\) by Dini's theorem.

\paragraph{(iii) Local regularity.}
The case $\ell_n\to\infty$ in (ii) identifies $(\Phi^*,U^{\rm abs})$ as
the unique bounded continuous viscosity solution of the HJB system \eqref{eq:abs-hjb}.
The variational forms of $H_\partial$ and $H_+$,
together with (H1) and the coefficients in \eqref{eq:stages} allows us to use a similar argument as in the proof of Theorem~\ref{thm:main}(iii).

\subsection{Verification by concatenation}\label{sec:abs-verification}

\paragraph{(iv) Verification.}
By (iii) and Lemma~\ref{lem:gibbs-reg}, the law of $X$ up to $T$ under
$\pi^{\partial,*}$ and the law of $Z$ up to $\theta$ under $\pi^{+,*}$
exist and are unique. By \eqref{eq:identity} and \eqref{eq:abs-hjb},
we have
\begin{align*}
 (\partial_t+\mathcal L_\partial^{\pi^{\partial,*}})\Phi^*
     +f_\partial^{\pi^{\partial,*}}-k_\partial(\pi^{\partial,*})&=0,\\
 (\partial_t+\mathcal L_+^{\pi^{+,*}})U^{\rm abs}
     +f_+^{\pi^{+,*}}-k_+(\pi^{+,*})&=0.
\end{align*}
Apply \eqref{eq:stopped-budget-shared} with $R=0$ to
$(w,\pi,\zeta)=(\Phi^*,\pi^{\partial,*},T)$ and
$(U^{\rm abs},\pi^{+,*},\theta)$, where the stopped values are
$g_\partial(X_T)$ and $G_{\Phi^*}(\theta,Z_\theta)$, respectively. We have
\begin{gather*}
 \E^{\pi^{\partial,*}}_{t,x}\!\int_t^T k_\partial(\pi^{\partial,*})(s,X_s)\,ds
 \le 2\|\Phi^*\|_\infty+T\|f_\partial\|_\infty,\\
 \E^{\pi^{+,*}}_{t,z}\!\int_t^\theta k_+(\pi^{+,*})(s,Z_s)\,ds
 \le 2\|U^{\rm abs}\|_\infty+T\|f_+\|_\infty,\\
 \Phi^*=J_\partial(\cdot;\pi^{\partial,*}),\qquad
 U^{\rm abs}=J_+^{\Phi^*}(\cdot;\pi^{+,*}).
\end{gather*}

To continue $X$ from the random point $(\tau, X_{\tau})$, we first construct a measurable family of continuation laws. For each deterministic starting point $(s,y)$, we denote $\mathbb P^\partial_{s,y}$ as the law of $X$ under $\pi^{\partial,*}$
started at $X_s= y$. Moreover, we extend each path to $[0,T]$ by setting $X_u= y$ for $u<s$. Then the starting condition together with a countable family of martingale tests
define a Borel set of $(s,y,\mathbb P)$.
By the uniqueness in Lemma~\ref{lem:gibbs-reg} and the Lusin--Souslin theorem, we can obtain that
$(s,y)\mapsto\mathbb P^\partial_{s,y}$ is Borel.
On $\{\tau<T\}$, conditionally on $\mathcal F_\theta$,
we continue $X$ with $\mathbb P^\partial_{\tau,X_\tau}$ and set $R=0$
thereafter.

To show admissibility of the joined law, we verify that the joint law solves the martingale
problem and yields a finite expected payoff. Denote $\E$
for expectation under the joined law.
For $\varphi\in C_c^\infty(\R^{d+1})$, we take the boundary test function as
$x\mapsto\varphi(x,0)$.
We show that the following process is a martingale:
\[
 M_s=\varphi(Z_s)-\varphi(z)
  -\!\int_t^{s\wedge\theta}\!\mathcal L_+^{\pi^{+,*}}\varphi(u,Z_u)\,du
  -\!\int_{s\wedge\theta}^{s}\!\mathcal L_\partial^{\pi^{\partial,*}}
       [\varphi(\cdot,0)](u,X_u)\,du .
\]
Set $N_s=M_s-M_{s\wedge\theta}$. For $t\le a<b\le T$ and bounded
$\mathcal F_a$-measurable random variable $H$, we have
\[
 \E[H(M_b-M_a)]
 =\E[H(M_{b\wedge\theta}-M_{a\wedge\theta})]+\E[H(N_b-N_a)].
\]
The first expectation vanishes by optional sampling.
For the second expectation, $N_b-N_a=0$ on $\{b<\theta\}$.
On $\{\theta\le a\}$, we use the boundary martingale property from $a$ to $b$.
On $\{a<\theta\le b\}$, $N_a=0$ and
$H\ind_{\{a<\theta\le b\}}$ is $\mathcal F_\theta$-measurable.
The boundary martingale starts at zero at $\theta$, so
\[
 \E[H\ind_{\{a<\theta\le b\}}(N_b-N_a)]
 =\E[H\ind_{\{a<\theta\le b\}}\E[N_b\mid\mathcal F_\theta]]=0.
\]
Thus $\E[H(M_b-M_a)]=0$, which proves the martingale property of $M$.

On $\{\tau<T\}$, the conditional expected
boundary entropy is
\[
 \E\!\left[\int_\tau^T k_\partial(\pi^{\partial,*})(s,X_s)\,ds
                 \,\middle|\,\mathcal F_\theta\right]
 =\E^{\pi^{\partial,*}}_{\tau,X_\tau}
   \int_\tau^T k_\partial(\pi^{\partial,*})(s,X_s)\,ds
 \le 2\|\Phi^*\|_\infty+T\|f_\partial\|_\infty .
\]
Hence, the joined expected entropy cost is finite:
\begin{align*}
 &\E\!\left[
   \int_t^\theta k_+(\pi^{+,*})(s,Z_s)\,ds
   +\ind_{\{\tau<T\}}\int_\theta^T k_\partial(\pi^{\partial,*})(s,X_s)\,ds
    \right]\\
 &\qquad\le 2\|U^{\rm abs}\|_\infty+T\|f_+\|_\infty
      +2\|\Phi^*\|_\infty+T\|f_\partial\|_\infty<\infty .
\end{align*}
As feedback policy take values in the respective sets of action laws, the joined paths satisfy the martingale problem, and the expected payoff is finite, we can conclude that the joined law is admissible.

For any admissible pair $(\nu^+,\nu^\partial)$, as the
conditional continuation given $\mathcal F_\theta$ is admissible 
from $(\tau,X_\tau)$ on $\{\tau<T\}$, we have
\[
 \E_{t,z}^{\nu^+,\nu^\partial}\!\left[
    g_\partial(X_T)+\int_\theta^T
       \big(f_\partial^{\nu_s^\partial}(s,X_s)
                  -k_\partial(\nu_s^\partial)\big)\,ds
      \,\middle|\,\mathcal F_\theta\right]
 \le \Phi^*(\tau,X_\tau).
\]
Let us define the payoff of the admissible pair by
\begin{align*}
 J(t,z;\nu^+,\nu^\partial)
 &:=\E_{t,z}^{\nu^+,\nu^\partial}\!
 \Bigg[
    \int_t^\theta
      \big(f_+^{\nu_s^+}(s,Z_s)-k_+(\nu_s^+)\big)\,ds\\
 &\qquad+\ind_{\{\tau<T\}}\left(
    \int_\theta^T
      \big(f_\partial^{\nu_s^\partial}(s,X_s)-k_\partial(\nu_s^\partial)\big)\,ds
      +g_\partial(X_T)\right)
    +\ind_{\{\tau\ge T\}}g_+(Z_T)
 \Bigg].
\end{align*}
Conditioning the boundary payoff on $\mathcal F_\theta$ and using
the preceding inequality, we get
\[
 J(t,z;\nu^+,\nu^\partial)\le J_+^{\Phi^*}(t,z;\nu^+)\le U^{\rm abs}(t,z).
\]
Since the joined Gibbs law attains $U^{\rm abs}$, we conclude that
\[
 U^{\rm abs}(t,z)=\sup_{(\nu^+,\nu^\partial)} J(t,z;\nu^+,\nu^\partial),
 \qquad z\in D .
\]
For a starting point on $\Gamma$, the boundary verification applies
directly.

\subsection{Convergence of the boundary and interior Gibbs feedbacks}\label{sec:abs-feedback}

\paragraph{Proof of Theorem~\ref{thm:abs}(v).}
The proof of Theorem~\ref{thm:main}(v) applies to the boundary iteration:
it uses only local classical regularity and value convergence, which is established
in (i)--(iii). Taking the indices $\ell_n\to\infty$ gives the boundary
conclusion. For the interior feedbacks,
\eqref{eq:identity} and \eqref{eq:side} give
\begin{equation*}
 (\partial_t+\mathcal L_+^{\pi_n^+})(U^{\rm abs}-U_n)
 =-\lambda_+\KL(\pi_n^+\Vert\pi^{+,*}),\qquad U^{\rm abs}-U_n\ge0.
\end{equation*}
On each compact $K\subset(0,T)\times D$, apply \eqref{eq:krylov} to the
gap PDE as in \eqref{eq:kl-local} by the convergence in (ii).
By Pinsker's inequality, as in Theorem~\ref{thm:main}(v), the total variation
distance \(\|\pi_n^+-\pi^{+,*}\|_{\TV}\) converges to zero in \(L^p(K)\)
as \(n\to\infty\), for every \(1\le p<\infty\).
\hfill\qedsymbol

\ \\
\textbf{Acknowledgements}: 
Shuoqing Deng is supported by Hong Kong RGC Early Career Scheme (ECS) under grant no. 26307125. Xiang Yu is supported by the Hong Kong RGC General Research Fund (GRF) under grants no.15211524, no.15214125 and no.15306523. Jiacheng Zhang is supported by the Hong Kong RGC Early Career Scheme (ECS) under grant no.24203525.

\end{document}